\documentclass[10pt]{article}

\usepackage{mathptmx,amsmath,amssymb,amsthm}
\usepackage{hyperref,tikz-cd}

\theoremstyle{plain}
\newtheorem{thm}{Theorem}[section]
\newtheorem{cor}[thm]{Corollary}
\newtheorem{lemma}[thm]{Lemma}

\theoremstyle{definition}
\newtheorem{ex}[thm]{Example}

\theoremstyle{remark}
\newtheorem{rem}[thm]{Remark}

\DeclareMathOperator{\GL}{GL}\DeclareMathOperator{\SL}{SL}
\DeclareMathOperator{\PSL}{PSL}\DeclareMathOperator{\Sp}{Sp}
\DeclareMathOperator{\Aut}{Aut}\DeclareMathOperator{\Out}{Out}
\DeclareMathOperator{\Hom}{Hom}\DeclareMathOperator{\Gal}{Gal}
\DeclareMathOperator{\Tr}{Tr}\DeclareMathOperator{\pr}{pr}
\DeclareMathOperator{\X}{X}

\newcommand{\eps}{\varepsilon}
\newcommand{\abs}[1]{\left\vert#1\right\vert}
\newcommand{\set}[1]{\left\{#1\right\}}
\newcommand{\norm}[1]{\left\vert \left\vert #1\right\vert\right\vert}
\newcommand{\paren}[1]{\left( #1 \right) }
\newcommand{\B}[1]{\ensuremath{\mathbf{#1}}}
\newcommand{\Cal}[1]{\ensuremath{\mathcal{#1}}}
\newcommand{\Hy}{\mathbf{H}}
\newcommand{\Q}{\mathbf{Q}}
\newcommand{\Z}{\mathbf{Z}}
\newcommand{\C}{\mathbf{C}}

\title{\textbf{Linear representations and profinite completions, I}}
\author{D.~B.~McReynolds, Ryan Spitler}

\begin{document}


\maketitle

\begin{abstract}
\noindent In this paper, we give a precise relationship between the finite dimensional, linear representation theory of a finitely generated group $\Gamma$ and its associated profinite completion $\widehat{\Gamma}$. Viewing $\widehat{\Gamma}$ as a discrete group, we fix a field $\Omega$ that is isomorphic to $\C$ and a linear algebraic group $\B{G}$, and we consider the space of homomorphisms of $\widehat{\Gamma}$ to $\B{G}(\Omega)$. For each prime $p$ (including $\infty$), we have the subset of homomorphisms that are continuous for some topology on $\Omega$ given by pull-back under an isomorphism $\Omega \to \C_p$. We show that the restriction map on representation spaces is a quotient map. In particular, the space of representations of $\Gamma$ is a quotient of the space of continuous representations of $\widehat{\Gamma}$. Additionally, we prove the same relationship for the character variety when $\B{G}$ is reductive. The fiber of the quotient map provides a natural invariant of a representation/character of $\Gamma$ called a profinite packet. Using this, we give a precise relationship between the representation spaces of profinitely equivalent groups $\Gamma,\Delta$. There is a bijection between the spaces of bounded representations of $\Gamma$ and $\Delta$ for a given $p$--adic topology on $\Omega$, though these bijections need not be compatible as the topology varies. When the isomorphism of profinite completions is induced by a homomorphism $\Delta \to \Gamma$, they are compatible and we recover the bijection between the representation spaces of $\Gamma$ and $\Delta$ due to Grothendieck. As applications, we show that representation rigidity properties like $p$--adic super-rigidity and $\B{G}$--rigidity are profinite invariants, and that the congruence completions of $\SL(2,\Z)$ and of $\SL(2,\mathcal{O}_E)$ are not the profinite completions of any finitely generated group, where $\mathcal{O}_E$ is the ring of integers of an imaginary quadratic field $E$.
\end{abstract}

\section{Introduction}

Profinite groups are essential in the foundations of Galois theory where the most important examples are the absolute Galois groups $\Gal(\overline{\Q}/E)$ of number fields $E$. Profinite groups also arise as key objects in the theory of fundamental groups of varieties and schemes where the geometric fundamental group, the profinite completion of the classical topological fundamental group, is afforded an outer action by the absolute Galois group of the field of definition. In the covering space theory of a semi-locally simply connected space, the fundamental group and conjugacy classes of subgroups govern covering space theory. The profinite completion is less natural, in some sense, here and in geometric group theory. Mal'cev connected residual finiteness (the profinite topology is Hausdorff) of a finitely presented group to a solution to the word problem and also conjugacy separability (conjugacy classes are closed in the profinite topology) to the conjugacy problem. The concept of the separability of a subgroup, which is equivalent to being closed in the profinite topology, is connected to the problem of lifting a proper immersion $N \to M$ to an embedding $N \to M'$ in some finite cover $M' \to M$. Nearly three decades of work by many people, including Thurston, Scott, Long, Reid, Long--Reid, Agol--Long--Reid, Wise, Hsu--Wise, Agol, and Agol--Groves--Manning, has revealed the importance and richness of the finite covering space theory of 3--manifolds. This led to solutions of major problems like the virtual Haken and virtual fibered conjectures and has further reenergized interest in rigidity problems for profinite completions. 

Given a finitely generated, residually finite group $\Gamma$, we say that $\Gamma$ is \textbf{profinitely rigid} if given any finitely generated, residually finite group $\Delta$ with $\widehat{\Gamma} \cong \widehat{\Delta}$, where these denote the associated profinite completions, then $\Gamma \cong \Delta$. When $\Gamma,\Delta$ have isomorphic profinite completions, we say they are \textbf{profinitely equivalent}. Prior to \cite{BMRS1}, there were no examples of profinitely rigid groups which contained a non-abelian free group, illustrating how difficult it is to establish (see \cite{Bri} for more on this topic). The success of \cite{BMRS1} and \cite{BMRS2} was achieved through leveraging the very special $\SL_2$--representation theory of the groups shown to be rigid. In order to use special properties of this nature, \cite{BMRS1} established a connection between the $\SL_2$--representation theory of a group with its profinite completion. We strengthen this connection and further generalize it to all linear algebraic groups.

Let $\Omega$ be a field that is abstractly isomorphic to $\C$. Set $\C_\infty = \C$ and, for a prime $p$, let $\C_p$ be the completion of the algebraic closure of $\Q_p$. Let $\Cal{V}$ be the set of absolute values on $\Omega$ obtained by pulling back the absolute value of $\C_p$ under an isomorphism $\Omega \to \C_p$, where $p$ is a prime or $p = \infty$ (see \S \ref{SS:Field}). For $w \in \Cal{V}$, we denote $\Omega$ with this absolute value by $\Omega_w$, a complete valued field, and we write $w \mid p$ when $w$ is obtained from $\C_p$. We denote the set of $w \in \Cal{V}$ with $w \mid p$ for some prime $p$ by $\Cal{V}_f$. Given a finitely generated group $\Gamma$ with profinite completion $\widehat{\Gamma}$, there is a homomorphism $\iota\colon \Gamma \to \widehat{\Gamma}$ with dense image. Given a subfield $K \subset \Omega$ and a $K$--defined linear algebraic group $\B{G}$, let $\Hom(\widehat{\Gamma},\B{G}(\Omega))$ be the set of homomorphisms of the discrete group $\widehat{\Gamma}$ and let $\iota^\star\colon \Hom(\widehat{\Gamma},\B{G}(\Omega)) \to \Hom(\Gamma,\B{G}(\Omega))$ be the induced map. For each $w \in \Cal{V}$, let $\Hom_c(\widehat{\Gamma},\B{G}(\Omega_w))$ be the subset of homomorphisms that are continuous with respect to the topology on $\B{G}(\Omega)$ induced by $w$ and define
\[ \Hom_c(\widehat{\Gamma},\B{G}(\Omega)) = \bigcup_{w \in \Cal{V}} \Hom_c(\widehat{\Gamma},\B{G}(\Omega_w)). \]
If $\widehat{\psi}\colon \widehat{\Gamma} \to \B{G}(\Omega)$ has finite image, then $\widehat{\psi}$ is continuous for every $w \in \Cal{V}$. However, a homomorphism with infinite image can be continuous only for $w$ lying over a single prime $p$, and never for $w \mid \infty$ (see Lemma \ref{L:01}).

For $w \in \Cal{V}_f$, we say that $\psi\colon \Gamma \to \B{G}(\Omega)$ is \textbf{bounded at $w$} if $\psi(\Gamma)$ has compact closure in $\B{G}(\Omega_w)$ and we denote the set of homomorphisms that are bounded at $w$ by $\Hom_b(\Gamma,\B{G}(\Omega_w))$. We define the \textbf{profinite packet} of $\psi \in \Hom(\Gamma,\B{G}(\Omega))$ to be the set of $\widehat{\psi} \in \Hom_c(\widehat{\Gamma},\B{G}(\Omega))$ with $\widehat{\psi} \circ \iota = \psi$. Our first result shows that $\Hom(\Gamma,\B{G}(\Omega))$ is the quotient of $\Hom_c(\widehat{\Gamma},\B{G}(\Omega))$ by the equivalence relation whose classes are the profinite packets.

\begin{thm}\label{T:MainHom}
Let $\Gamma$ be a finitely generated group, $K \subset \Omega$ a subfield, and $\B{G}$ a $K$--defined linear algebraic group.
\begin{itemize}
\item[(1)]
The map $\iota^\star\colon \Hom_c(\widehat{\Gamma},\B{G}(\Omega)) \to \Hom(\Gamma,\B{G}(\Omega))$ is surjective.
\item[(2)]
For each $w \in \Cal{V}$, the restriction of $\iota^\star$ to $\Hom_c(\widehat{\Gamma},\B{G}(\Omega_w))$ is injective. Its image is $\Hom_b(\Gamma,\B{G}(\Omega_w))$ when $w \in \Cal{V}_f$ and is the subset of homomorphisms with finite image when $w \mid \infty$.
\item[(3)]
If $\psi \in \Hom(\Gamma,\B{G}(\Omega))$ has finite image, then the profinite packet of $\psi$ is a single homomorphism.
\item[(4)]
If $\psi \in \Hom(\Gamma,\B{G}(\Omega))$ has infinite image, then for all but finitely many primes $p$ there exists $w \mid p$ such that the profinite packet of $\psi$ contains an element of $\Hom_c(\widehat{\Gamma},\B{G}(\Omega_w))$. Moreover, no element of the packet is in both $\Hom_c(\widehat{\Gamma},\B{G}(\Omega_w))$ and $\Hom_c(\widehat{\Gamma},\B{G}(\Omega_{w'}))$ when $w,w'$ lie over distinct primes.
\end{itemize}
\end{thm}

By (2), for each $w \in \Cal{V}$, the profinite packet of $\psi$ contains at most one element of $\Hom_c(\widehat{\Gamma},\B{G}(\Omega_w))$. We denote this element by $\psi_w$ when it exists and observe that any element of the packet determines $\psi$. We note that there can exist homomorphisms of $\widehat{\Gamma}$ that are not continuous for any $w \in \Cal{V}$ (see Remark \ref{R:DC}). However, by (1), the restriction to $\Gamma$ of such a homomorphism is also the restriction of a continuous one and so
\[ \iota^\star(\Hom(\widehat{\Gamma},\B{G}(\Omega))) = \iota^\star(\Hom_c(\widehat{\Gamma},\B{G}(\Omega))) = \Hom(\Gamma,\B{G}(\Omega)). \]

When $\B{G}$ is reductive, let $\X(\Lambda,\B{G}(\Omega))$ denote the $\B{G}$--character space of a group $\Lambda$ (see \S \ref{SS:Char}). The map $\iota^\star$ induces a map $\overline{\iota^\star}\colon \X(\widehat{\Gamma},\B{G}(\Omega)) \to \X(\Gamma,\B{G}(\Omega))$. We write $\X_c$ and $\X_b$ in place of $\Hom_c$ and $\Hom_b$ for the corresponding sets of characters. We define the \textbf{profinite packet} of $\chi \in \X(\Gamma,\B{G}(\Omega))$ to be the set of $\widehat{\chi} \in \X_c(\widehat{\Gamma},\B{G}(\Omega))$ with $\overline{\iota^\star}(\widehat{\chi}) = \chi$.

\begin{thm}\label{T:MainChar}
Let $\Gamma$ be a finitely generated group, $K \subset \Omega$ a subfield, and $\B{G}$ a $K$--defined, reductive, linear algebraic group.
\begin{itemize}
\item[(1)]
The map $\overline{\iota^\star}\colon \X_c(\widehat{\Gamma},\B{G}(\Omega)) \to \X(\Gamma,\B{G}(\Omega))$ is surjective.
\item[(2)]
For each $w \in \Cal{V}_f$, the restriction of $\overline{\iota^\star}$ to $\X_c(\widehat{\Gamma},\B{G}(\Omega_w))$ is injective and its image is $\X_b(\Gamma,\B{G}(\Omega_w))$.
\item[(3)]
If $\chi \in \X(\Gamma,\B{G}(\Omega))$ is the character of a homomorphism with finite image, then the profinite packet of $\chi$ is a single character.
\item[(4)]
If $\chi \in \X(\Gamma,\B{G}(\Omega))$ is not the character of a homomorphism with finite image, then for all but finitely many primes $p$ there exists $w \mid p$ such that the profinite packet of $\chi$ contains an element of $\X_c(\widehat{\Gamma},\B{G}(\Omega_w))$. Moreover, no element of the packet is in both $\X_c(\widehat{\Gamma},\B{G}(\Omega_w))$ and $\X_c(\widehat{\Gamma},\B{G}(\Omega_{w'}))$ when $w,w'$ lie over distinct primes.
\end{itemize}
\end{thm}

In the remainder of the introduction, $\Gamma$ is a finitely generated group, $K \subset \Omega$ is a subfield, and $\B{G}$ is a $K$--defined linear algebraic group.

\textbf{Grothendieck pairs.} Motivated by fundamental groups in algebraic geometry, Grothendieck \cite{Groth} considered a refinement of profinite equivalence. Given finitely presented, residually finite groups $\Gamma,\Delta$, he assumed that there exists a homomorphism $\varphi\colon \Delta \to \Gamma$ that induces an isomorphism $\varphi_\star\colon \widehat{\Delta} \to \widehat{\Gamma}$ of profinite completions. He asked whether or not this implied that $\varphi$ was an isomorphism. This was answered in the negative by Bridson--Grunewald \cite{BG}. We call such pairs \textbf{Grothendieck pairs}. While non-trivial Grothendieck pairs exist, Grothendieck proved that under these circumstances, the groups $\Gamma,\Delta$ have the same finite dimensional representation theory. Specifically, for every commutative ring $A$ and every $n \geq 1$, the induced map $\Hom(\Gamma,\GL(n,A)) \to \Hom(\Delta,\GL(n,A))$ is a bijection; that is, $\varphi$ induces an isomorphism of the representation schemes of $\Gamma$ and $\Delta$.

Via our work here, we reprove this bijection on $\Omega$--points and show that it is compatible with profinite packets. Writing $\iota_\Gamma$ and $\iota_\Delta$ for the inclusion maps, we have $\varphi_\star \circ \iota_\Delta = \iota_\Gamma \circ \varphi$. Pre-composition with $\varphi$ and $\varphi_\star$ gives maps
\begin{align*}
\varphi^\star &\colon \Hom(\Gamma,\B{G}(\Omega)) \longrightarrow \Hom(\Delta,\B{G}(\Omega)),\\
(\varphi_\star)^\star &\colon \Hom_c(\widehat{\Gamma},\B{G}(\Omega)) \longrightarrow \Hom_c(\widehat{\Delta},\B{G}(\Omega)).
\end{align*}
When $\B{G}$ is reductive, maps on the associated character spaces will be denoted in the same way. The map $(\varphi_\star)^\star$ is a bijection since $\varphi_\star$ is a homeomorphism.

\begin{thm}\label{T:Groth}
Let $\Delta$ be a finitely generated group and let $\varphi\colon \Delta \to \Gamma$ be a homomorphism such that $\varphi_\star\colon \widehat{\Delta} \to \widehat{\Gamma}$ is an isomorphism.
\begin{itemize}
\item[(1)]
The map $\varphi^\star\colon \Hom(\Gamma,\B{G}(\Omega)) \to \Hom(\Delta,\B{G}(\Omega))$ is a bijection and, for each $\psi \in \Hom(\Gamma,\B{G}(\Omega))$, the map $(\varphi_\star)^\star$ restricts to a bijection from the profinite packet of $\psi$ to the profinite packet of $\varphi^\star(\psi)$.
\item[(2)]
Let $\psi \in \Hom(\Gamma,\B{G}(\Omega))$ and $\tau = \varphi^\star(\psi)$. For $w \in \Cal{V}_f$, $\psi$ is bounded at $w$ if and only if $\tau$ is bounded at $w$, in which case $\tau_w = (\varphi_\star)^\star(\psi_w)$ and the subgroups $\tau(\Delta)$ and $\psi(\Gamma)$ have the same closure in $\B{G}(\Omega_w)$. Moreover, $\tau(\Delta)$ and $\psi(\Gamma)$ have the same Zariski closure in $\B{G}(\Omega)$, and $\tau(\Delta)$ is finite if and only if $\psi(\Gamma)$ is finite.
\item[(3)]
The map $\varphi^\star$ in (1) is a bijective morphism of affine varieties and, for each $w \in \Cal{V}_f$, it restricts to a homeomorphism from $\Hom_b(\Gamma,\B{G}(\Omega_w))$ to $\Hom_b(\Delta,\B{G}(\Omega_w))$ for the topologies of pointwise convergence in $\B{G}(\Omega_w)$.
\item[(4)]
If $\B{G}$ is reductive, then $\varphi^\star\colon \X(\Gamma,\B{G}(\Omega)) \to \X(\Delta,\B{G}(\Omega))$ is a bijective morphism of affine varieties which restricts to a bijection from $\X_b(\Gamma,\B{G}(\Omega_w))$ to $\X_b(\Delta,\B{G}(\Omega_w))$ for each $w \in \Cal{V}_f$. Moreover, for each $\chi \in \X(\Gamma,\B{G}(\Omega))$, the map $(\varphi_\star)^\star$ restricts to a bijection from the profinite packet of $\chi$ to the profinite packet of $\varphi^\star(\chi)$.
\end{itemize}
\end{thm}

In particular, the pair $((\varphi_\star)^\star,\varphi^\star)$ is an isomorphism of the quotient maps for $\Hom$ and character spaces
\[ \begin{tikzcd} \Hom_c(\widehat{\Delta},\B{G}(\Omega)) \arrow[dd,"\iota^\star_\Delta"'] & & \Hom_c(\widehat{\Gamma},\B{G}(\Omega)) \arrow[dd,"\iota_\Gamma^\star"] \arrow[ll,"(\varphi_\star)^\star"',"\cong"] \\ & & \\ \Hom(\Delta,\B{G}(\Omega)) & & \Hom(\Gamma,\B{G}(\Omega)), \arrow[ll,"\varphi^\star","\cong"'] \end{tikzcd} \]
and
\[ \begin{tikzcd} \X_c(\widehat{\Delta},\B{G}(\Omega)) \arrow[dd,"\overline{\iota^\star_\Delta}"'] & & \X_c(\widehat{\Gamma},\B{G}(\Omega)) \arrow[dd,"\overline{\iota_\Gamma^\star}"] \arrow[ll,"(\varphi_\star)^\star"',"\cong"] \\ & & \\ \X(\Delta,\B{G}(\Omega)) & & \X(\Gamma,\B{G}(\Omega)). \arrow[ll,"\varphi^\star","\cong"'] \end{tikzcd} \]
We note that the result of Grothendieck \cite{Groth} is stronger than Theorem \ref{T:Groth} (1) as it gives an isomorphism of the representation schemes and not only a bijection on $\Omega$--points. Recall that the \textbf{pro-algebraic completion} of a group $\Lambda$ over a field $K$ is the pro-algebraic group $\Lambda^{alg}_K = \varprojlim \B{H}$, where the inverse limit is over the pairs $(\B{H},\rho)$ with $\B{H}$ a $K$--defined linear algebraic group and $\rho\colon \Lambda \to \B{H}(K)$ a homomorphism with Zariski dense image, together with the induced homomorphism $\iota^{alg}_\Lambda\colon \Lambda \to \Lambda^{alg}_K(K)$ (see \S \ref{SS:Groth} and \cite{HM,BLMM}). Theorem \ref{T:Groth} yields the following.

\begin{cor}\label{C:ProAlg}
Let $\Delta$ and $\varphi\colon \Delta \to \Gamma$ be as in Theorem \ref{T:Groth} and let $K \subset \Omega$ be a subfield.
\begin{itemize}
\item[(1)]
For $\psi \in \Hom(\Gamma,\B{G}(\Omega))$, we have $\psi(\Gamma) \leq \B{G}(K)$ if and only if $\varphi^\star(\psi)(\Delta) \leq \B{G}(K)$. In particular, $\varphi^\star$ restricts to a bijection $\Hom(\Gamma,\B{G}(K)) \to \Hom(\Delta,\B{G}(K))$.
\item[(2)]
The homomorphism $\varphi$ induces an isomorphism $\varphi^{alg}\colon \Delta^{alg}_K \to \Gamma^{alg}_K$ of pro-algebraic groups over $K$ with $\varphi^{alg} \circ \iota^{alg}_\Delta = \iota^{alg}_\Gamma \circ \varphi$.
\end{itemize}
\end{cor}

Grothendieck \cite{Groth} proved that a Grothendieck pair induces an equivalence between the categories of finite dimensional representations of $\Gamma$ and $\Delta$ over any commutative ring, and Corollary \ref{C:ProAlg} (2) is a consequence of his result. We include it since it follows directly from Theorem \ref{T:Groth} and makes no use of the representation schemes.

\textbf{Profinite equivalence.} Now assume only that we have an isomorphism $\varphi\colon \widehat{\Gamma} \to \widehat{\Delta}$. Using the induced bijection $\varphi^\star\colon \Hom_c(\widehat{\Delta},\B{G}(\Omega)) \to \Hom_c(\widehat{\Gamma},\B{G}(\Omega))$ to identify these sets, both $\Hom(\Gamma,\B{G}(\Omega))$ and $\Hom(\Delta,\B{G}(\Omega))$ are quotients of the same set but by different equivalence relations. What survives is a correspondence on the individual pieces of the coverings of the two $\Hom$--spaces by the sets of homomorphisms that are bounded at a given $w$. For $w \in \Cal{V}_f$ and $\tau \in \Hom_b(\Delta,\B{G}(\Omega_w))$, we define $\Psi_w(\tau) = \tau_w \circ \varphi \circ \iota_\Gamma \in \Hom(\Gamma,\B{G}(\Omega))$.

\begin{thm}\label{T:ProfEq}
Let $\Delta$ be a finitely generated group and $\varphi\colon \widehat{\Gamma} \to \widehat{\Delta}$ an isomorphism. For each $w \in \Cal{V}_f$, the following hold.
\begin{itemize}
\item[(1)]
$\Psi_w$ is a bijection from $\Hom_b(\Delta,\B{G}(\Omega_w))$ to $\Hom_b(\Gamma,\B{G}(\Omega_w))$ and is a homeomorphism for the topologies of pointwise convergence in $\B{G}(\Omega_w)$.
\item[(2)]
$\Psi_w$ is equivariant for conjugation by $\B{G}(\Omega)$ and, for each $\tau \in \Hom_b(\Delta,\B{G}(\Omega_w))$, the subgroups $\tau(\Delta)$ and $\Psi_w(\tau)(\Gamma)$ have the same closure in $\B{G}(\Omega_w)$. In particular, $\Psi_w$ preserves the subsets of homomorphisms with finite image, with infinite image, and with Zariski dense image.
\item[(3)]
If $\B{G}$ is reductive, then $\Psi_w$ induces a bijection $\overline{\Psi_w}\colon \X_b(\Delta,\B{G}(\Omega_w)) \to \X_b(\Gamma,\B{G}(\Omega_w))$ which preserves the subsets of characters of homomorphisms with finite image.
\end{itemize}
\end{thm}

Unlike the Grothendieck pair setting, the maps $\Psi_w$ depend on the choice of the isomorphism $\varphi$ and need not agree on the overlaps of the pieces (see Example \ref{Ex:NoGlue}). Thus, in general, this provides only a local correspondence.

\textbf{Representation rigidity.} Assume that $\B{G}$ is reductive. We say that $\Gamma$ is \textbf{$\B{G}$--rigid} if $\X(\Gamma,\B{G}(\Omega))$ is finite. We say that $\Gamma$ is \textbf{$p$--adic super-rigid} if $\X(\Gamma,\GL(n,\Omega))$ is finite for all $n \geq 1$. These definitions do not involve any topology on $\Omega$. Likewise, we say $\widehat{\Gamma}$ is \textbf{$\B{G}$--rigid} if $\X_c(\widehat{\Gamma},\B{G}(\Omega_w))$ is finite for all $w \in \Cal{V}_f$ and \textbf{$p$--adic super-rigid} if $\X_c(\widehat{\Gamma},\GL(n,\Omega_w))$ is finite for all $n\geq 1$ and all $w \in \Cal{V}_f$.

\begin{thm}\label{T:3}
Assume that $\B{G}$ is reductive.
\begin{itemize}
\item[(1)]
The following are equivalent.
\begin{itemize}
\item[(a)]
$\Gamma$ is $\B{G}$--rigid.
\item[(b)]
$\widehat{\Gamma}$ is $\B{G}$--rigid.
\item[(c)]
For every $w \in \Cal{V}_f$, all but finitely many characters in $\X_c(\widehat{\Gamma},\B{G}(\Omega_w))$ are characters of homomorphisms with finite image.
\end{itemize}
\item[(2)]
$\Gamma$ is $p$--adic super-rigid if and only if $\widehat{\Gamma}$ is $p$--adic super-rigid.
\end{itemize}
\end{thm}

By (c), the $\B{G}$--rigidity of $\Gamma$ can be verified using only the continuous homomorphisms of $\widehat{\Gamma}$ with infinite image. Since the conditions on $\widehat{\Gamma}$ in Theorem \ref{T:3} only depend on $\widehat{\Gamma}$, these rigidity properties are profinite invariants. For $\B{G} = \SL_2$ or $\PSL_2$, the closely related statement that the number of Zariski dense characters is a profinite invariant was proven in \cite[Prop 4.1]{BMRS1}.

\begin{cor}\label{C:1}
Assume that $\Delta$ is a finitely generated group with $\widehat{\Gamma} \cong \widehat{\Delta}$ and $\B{G}$ is reductive.
\begin{itemize}
\item[(1)]
$\Gamma$ is $\B{G}$--rigid if and only if $\Delta$ is $\B{G}$--rigid.
\item[(2)]
$\Gamma$ is $p$--adic super-rigid if and only if $\Delta$ is $p$--adic super-rigid.
\end{itemize}
\end{cor}

When $\Gamma$ is $\B{G}$--rigid, the local correspondence of Theorem \ref{T:ProfEq} becomes global.

\begin{cor}\label{C:2}
Assume that $\Delta$ is a finitely generated group, $\varphi\colon \widehat{\Gamma} \to \widehat{\Delta}$ is an isomorphism, and $\B{G}$ is reductive. If $\Gamma$ is $\B{G}$--rigid, then there exists $w \in \Cal{V}_f$ such that $\X_b(\Gamma,\B{G}(\Omega_w)) = \X(\Gamma,\B{G}(\Omega))$ and $\X_b(\Delta,\B{G}(\Omega_w)) = \X(\Delta,\B{G}(\Omega))$. In particular, $\overline{\Psi_w}\colon \X(\Delta,\B{G}(\Omega)) \to \X(\Gamma,\B{G}(\Omega))$ is a bijection and $\abs{\X(\Gamma,\B{G}(\Omega))} = \abs{\X(\Delta,\B{G}(\Omega))}$.
\end{cor}

\textbf{Congruence completions.} Finally, we use the connection between the rigidity of $\Gamma$ and of $\widehat{\Gamma}$ to show that certain profinite groups are not profinite completions. Let $E$ be a number field with ring of integers $\mathcal{O}_E$ and let $\widehat{\mathcal{O}_E}$ denote the profinite completion of the ring $\mathcal{O}_E$. The profinite group $\SL(2,\widehat{\mathcal{O}_E})$ is the congruence completion of $\SL(2,\mathcal{O}_E)$, by which we mean the completion of $\SL(2,\mathcal{O}_E)$ with respect to the topology given by its congruence subgroups. It contains $\SL(2,\mathcal{O}_E)$ as a dense subgroup and, when $E = \Q$, it is $\SL(2,\widehat{\Z})$.

\begin{thm}\label{T:NonExist}
Let $E/\Q$ be an imaginary quadratic extension with ring of integers $\mathcal{O}_E$. There is no finitely generated group $\Gamma$ such that $\widehat{\Gamma}$ is isomorphic to the congruence completion $\SL(2,\widehat{\Z})$ of $\SL(2,\Z)$ or to the congruence completion $\SL(2,\widehat{\mathcal{O}_E})$ of $\SL(2,\mathcal{O}_E)$.
\end{thm}

To prove Theorem \ref{T:NonExist}, we first show that, for each $w \in \Cal{V}_f$, the open subgroups of these congruence completions have only finitely many characters of continuous homomorphisms to $\SL(2,\Omega_w)$ with infinite image (Lemma \ref{L:Classify}). By Theorem \ref{T:3}, every finite index subgroup of a group $\Gamma$ as in Theorem \ref{T:NonExist} would then be $\SL_2$--rigid. On the other hand, following the method of \cite[\S 4]{BMRS1}, we show that such a group $\Gamma$ would have a finite index subgroup with a Zariski dense representation to $\SL(2,\Z)$ or $\SL(2,\mathcal{O}_E)$ (Lemmas \ref{L:TraceField} and \ref{L:Integral}). Finitely generated, Zariski dense subgroups of $\SL(2,\Z)$ and $\SL(2,\mathcal{O}_E)$ have finite index subgroups that surject $\Z$ (Lemma \ref{L:SurjectZ}) and so $\Gamma$ would have a finite index subgroup that is not $\SL_2$--rigid. Theorem \ref{T:NonExist} is similar in spirit to a result of Lubotzky \cite{Lub} which showed groups like $\SL(n,\Z_p)$ are not profinite completions of any finitely generated group using linear representations.


\textbf{Acknowledgements and AI disclosure.} The authors would like to thank Alan Reid for his support and encouragement. The authors would also like to thank Alan Reid and Henry Wilton for helpful discussions on this project. Fable 5.1 was used in the post-production phase as the first author needs reading and writing assistants due to vision issues. This helped in restructuring the paper, cleaning up/simplifying some of the proofs, and for the examples in Example \ref{Ex:NoGlue} and Remark \ref{R:DC}. The authors take full responsibility for all of the content of this paper.

\textbf{About this paper.} This paper is a prequel to \cite{MS} (which is based on \cite{Spit}). The core ideas in this paper are at the heart of \S 4 of \cite{BMRS1} which was one of the main technical representation theoretic tools in the rigidity proofs. More technical aspects of this relationship and generalizations of Theorem \ref{T:3}, Corollary \ref{C:2}, and Theorem \ref{T:NonExist} will be treated in \cite{MS}. The first author chose to work with $\C_p$ mostly to annoy the second author for leaving math. 

\section{Preliminaries}

\subsection{The Field $\Omega$}\label{SS:Field}

For the remainder of the paper, $\Gamma$ will denote a fixed, finitely generated group. Up to isomorphism, there is a unique field $\Omega$ with cardinality $\abs{\C}$ that is algebraically closed and with characteristic $0$. We fix $\Omega$ once and for all and endow $\Omega$ with the Zariski topology. We will denote the set of integer primes $p$ by $\mathrm{P}$. Let $\C_\infty = \C$ with its usual absolute value $\abs{\cdot}_\infty$ and, for $p \in \mathrm{P}$, let $\C_p$ be the metric completion of $\overline{\Q_p}$, the algebraic closure of the $p$--adic field $\Q_p$, with its absolute value $\abs{\cdot}_p$ normalized by $\abs{p}_p = p^{-1}$. Each of these fields is algebraically closed, of characteristic $0$, and of cardinality $\abs{\C}$, and so is isomorphic to $\Omega$ as an abstract field. For $v \in \mathrm{P} \cup \set{\infty}$, we define $\Cal{V}_v$ to be the set of absolute values on $\Omega$ defined by $\abs{x}_w = \abs{\sigma(x)}_v$ where $\sigma\colon \Omega \to \C_v$ is an isomorphism. We set
\[ \Cal{V}_f = \bigcup_{p \in \mathrm{P}} \Cal{V}_p, \quad \Cal{V} = \Cal{V}_\infty \cup \Cal{V}_f. \]
For $w \in \Cal{V}_v$, we say \textbf{$w$ lies over $v$} and write $w \mid v$. We denote the topology on $\Omega$ associated to $w \in \Cal{V}$ by $T_w$ and denote $\Omega$ with this absolute value/topology by $\Omega_w$. By construction, $\Omega_w$ is a complete valued field which is isometric to $\C$ when $w \mid \infty$ and to $\C_p$ when $w \mid p$. The group $\Aut(\Omega)$ acts on $\Cal{V}$ by $\abs{x}_{\alpha \cdot w} = \abs{\alpha^{-1}(x)}_w$ and this action is transitive on each $\Cal{V}_v$. For $w \mid p$, we denote the valuation ring of $\Omega_w$ by $\mathcal{O}_w = \set{x \in \Omega~:~\abs{x}_w \leq 1}$. The closure of $\Q$ in $\Omega_w$ is a copy of $\Q_p$ and the subfield of elements of $\Omega_w$ that are algebraic over this copy of $\Q_p$ is dense. We note that $\Omega_w$ is not locally compact as $\mathcal{O}_w$ is not compact.

\begin{rem}\label{R:AllPlaces}
If $x \in \Omega$ is transcendental over $\Q$, then for every $p \in \mathrm{P}$ there exist $w,w' \in \Cal{V}_p$ with $\abs{x}_w = 1$ and $\abs{x}_{w'} \ne 1$. In particular, if we only took one $w_p \in \Cal{V}_p$, it is possible that $\abs{x}_{w_p} \ne 1$ for every $p$. In that case, the homomorphism $\Z \to \Omega^\times$ that sends $1$ to $x$ does not extend to a homomorphism of $\widehat{\Z}$ that is continuous with respect to any of the topologies $T_{w_p}$. This is why we must take all of the possible pullback metrics.
\end{rem}

\subsection{Algebraic Groups}

Throughout the remainder of the article, $K \subset \Omega$ will be a subfield and $\B{G}$ will be a $K$--defined linear algebraic group. We fix a $K$--embedding $\B{G}(\Omega) \leq \GL(n,\Omega)$ and can endow $\B{G}(\Omega)$ with various topologies coming from $\Omega$. For $w \in \Cal{V}$, we write $\B{G}(\Omega_w) \leq \GL(n,\Omega_w)$ to denote that we are using the topology associated to $T_w$. This is a topological group and $\B{G}(\Omega_w)$ is closed in $\GL(n,\Omega_w)$. For $w \in \Cal{V}_f$ and $g \in \mathrm{M}(n,\Omega)$, we denote the maximum of the absolute values $\abs{\cdot}_w$ of the coefficients of $g$ by $\norm{g}_w$. The subgroup $\GL(n,\mathcal{O}_w)$ is open in $\GL(n,\Omega_w)$ and consists of the $g \in \GL(n,\Omega)$ with $\norm{g}_w \leq 1$ and $\abs{\det g}_w = 1$. As $\Omega_w$ is not locally compact, neither is $\B{G}(\Omega_w)$ in general. The following replaces the usual structure theory of compact $p$--adic analytic groups.

\begin{lemma}\label{L:Compact}
Let $w \in \Cal{V}$.
\begin{itemize}
\item[(1)]
If $w \mid \infty$, then every continuous homomorphism from a profinite group to $\GL(n,\Omega_w)$ has finite image.
\item[(2)]
If $w \mid p$ for $p \in \mathrm{P}$, then every compact subgroup $H \leq \GL(n,\Omega_w)$ is profinite, has an open pro--$p$ subgroup, and is conjugate in $\GL(n,\Omega)$ into $\GL(n,\mathcal{O}_w)$.
\end{itemize}
\end{lemma}

\begin{proof}
For (1), $\GL(n,\C)$ has a neighborhood $V$ of the identity that contains no non-trivial subgroup. If $\widehat{\psi}$ is a continuous homomorphism from a profinite group, then $\widehat{\psi}^{-1}(V)$ contains an open subgroup $U$. As $\widehat{\psi}(U)$ is a subgroup contained in $V$, it is trivial and so $\widehat{\psi}$ has finite image.

For (2), since $\Omega_w$ is totally disconnected, $H$ is a compact, totally disconnected group and so is profinite. The set $\mathrm{K}_w$ of $g \in \GL(n,\mathcal{O}_w)$ with $\norm{g - 1}_w < 1$ is an open subgroup of $\GL(n,\Omega_w)$. Given $g \in \mathrm{K}_w$, we have
\[ \norm{g^p - 1}_w \leq \max\set{p^{-1}\norm{g-1}_w,\norm{g-1}_w^p} \]
and so $g^{p^k}$ converges to the identity as $k \to \infty$. Hence, every element of every finite continuous quotient of $H \cap \mathrm{K}_w$ has order a power of $p$. As $H \cap \mathrm{K}_w$ is open in $H$, we see that $H \cap \mathrm{K}_w$ is an open pro--$p$ subgroup of $H$. Finally, $H_0 = H \cap \GL(n,\mathcal{O}_w)$ is open in $H$ and so has finite index. It follows that the $\mathcal{O}_w$--submodule of $\Omega^n$ given by
\[ L = \sum_{hH_0 \in H/H_0} h\mathcal{O}_w^n \]
is finitely generated, torsion-free, spans $\Omega^n$, and is $H$--stable. As $\mathcal{O}_w$ is a valuation ring, $L$ is free of rank $n$. Taking $g \in \GL(n,\Omega)$ with $g\mathcal{O}_w^n = L$, we have $g^{-1}Hg \leq \GL(n,\mathcal{O}_w)$.
\end{proof}

\begin{rem}
A compact subgroup of $\GL(n,\Omega_w)$ for $w \mid p$ need not be a $p$--adic analytic group, even if it is topologically finitely generated. This is one difference between working with $\C_p$ and with $\overline{\Q_p}$, where every compact subgroup of $\GL(n,\overline{\Q_p})$ is contained in $\GL(n,F)$ for a finite extension $F/\Q_p$ (see \cite[Lemma 2.4]{MS}). Lemma \ref{L:Compact} is all that we will need.
\end{rem}

\subsection{Profinite Preliminaries}

Given a finitely generated group $\Gamma$, we can equip $\Gamma$ with the \textbf{profinite topology} $T_{pro}$ which is given by setting the finite index subgroups of $\Gamma$ to be a neighborhood basis for the identity element. This topological group structure arises from a left-invariant pseudo-metric $d_{pro}$ on $\Gamma$ where the set of elements $\gamma \in \Gamma$ such that $d_{pro}(\gamma,1) = 0$ is
\[ N_\Gamma = \bigcap_{[\Gamma:\Lambda]<\infty} \Lambda, \]
where $[\Gamma:\Lambda]$ is the index of $\Lambda \leq \Gamma$. Passing to $\Gamma/N_\Gamma$, the pseudo-metric $d_{pro}$ descends to a metric. The profinite completion $\widehat{\Gamma}$ of $\Gamma$ is the pseudo-metric completion of $\Gamma$ with respect to $d_{pro}$. This is a metric group with a complete metric and is compact in the associated metric topology. It follows that $\widehat{\Gamma} = \widehat{\Gamma/N_\Gamma}$. By a theorem of Mal'cev \cite{Mal}, finitely generated linear groups are residually finite, and so every homomorphism $\Gamma \to \B{G}(\Omega)$ is trivial on $N_\Gamma$. Hence $\Hom(\Gamma,\B{G}(\Omega)) = \Hom(\Gamma/N_\Gamma,\B{G}(\Omega))$ and nothing is lost by assuming $N_\Gamma = 1$, which is to say that $\Gamma$ is \textbf{residually finite}. We will assume this throughout. By construction, there is an injective group homomorphism $\iota\colon \Gamma \to \widehat{\Gamma}$ with dense image. We write $\iota_\Gamma$ when the group needs to be specified. Every homomorphism from $\Gamma$ to a profinite group $H$ extends uniquely to a continuous homomorphism $\widehat{\Gamma} \to H$. If $\Gamma'$ is a finite index subgroup of $\Gamma$, then the closure of $\iota(\Gamma')$ in $\widehat{\Gamma}$ is an open subgroup which is isomorphic to $\widehat{\Gamma'}$.

We will view $\widehat{\Gamma}$ both as a topological group and as a discrete group. What makes the latter reasonable is the following theorem of Nikolov--Segal \cite{NS}: since $\Gamma$ is finitely generated, every finite index subgroup of $\widehat{\Gamma}$ is open. In particular, every homomorphism from $\widehat{\Gamma}$ to a profinite group is continuous and every isomorphism $\widehat{\Gamma} \to \widehat{\Delta}$ of abstract groups, for finitely generated $\Gamma,\Delta$, is a homeomorphism.

\section{$\Hom$--spaces}

In this section, we prove Theorem \ref{T:MainHom} and Theorem \ref{T:MainChar}.

\subsection{Generalities}

Given groups $\Lambda$ and $G$, let $\Hom(\Lambda,G)$ denote the set of homomorphisms $\psi\colon \Lambda \to G$. No topology on $\Lambda$ or $G$ is used here. In particular, $\Hom(\widehat{\Gamma},G)$ is the set of all homomorphisms of the discrete group $\widehat{\Gamma}$ to $G$. We have an induced map $\iota^\star\colon \Hom(\widehat{\Gamma},G) \to \Hom(\Gamma,G)$ defined by $\iota^\star(\widehat{\psi}) = \widehat{\psi} \circ \iota$. When $G$ is a topological group, we define $\Hom_{c,pro}(\Gamma,G)$ to be the set of homomorphisms $\psi\colon \Gamma \to G$ such that $\psi$ is continuous with respect to $T_{pro}$. Likewise, we define $\Hom_c(\widehat{\Gamma},G)$ to be the set of continuous homomorphisms $\widehat{\psi}\colon \widehat{\Gamma} \to G$.

\begin{lemma}\label{L:MetricGroupLemma}
Let $G$ be a Hausdorff topological group and $\iota^\star\colon \Hom(\widehat{\Gamma},G) \to \Hom(\Gamma,G)$ be the induced map.
\begin{itemize}
\item[(1)]
The restriction of $\iota^\star$ to $\Hom_c(\widehat{\Gamma},G)$ is injective.
\item[(2)]
$\iota^\star(\Hom_c(\widehat{\Gamma},G))$ is the set of $\psi \in \Hom_{c,pro}(\Gamma,G)$ such that $\psi(\Gamma)$ has compact closure in $G$.
\end{itemize}
\end{lemma}

\begin{proof}
(1) holds since $\iota(\Gamma)$ is dense in $\widehat{\Gamma}$ and $G$ is Hausdorff. For (2), if $\widehat{\psi} \in \Hom_c(\widehat{\Gamma},G)$, then $\widehat{\psi} \circ \iota$ is continuous with respect to $T_{pro}$ and has image in the compact group $\widehat{\psi}(\widehat{\Gamma})$. Conversely, if $\psi \in \Hom_{c,pro}(\Gamma,G)$ and the closure $H$ of $\psi(\Gamma)$ is compact, then $\psi\colon \Gamma \to H$ is uniformly continuous with respect to $T_{pro}$. As $H$ is complete, $\psi$ extends to a continuous homomorphism $\widehat{\psi}\colon \widehat{\Gamma} \to H$ with $\psi = \widehat{\psi} \circ \iota$.
\end{proof}

\subsection{Linear Representations of $\widehat{\Gamma}$ and a Description of $\Hom_c(\widehat{\Gamma},\B{G}(\Omega))$}

We start with the set $\Hom(\widehat{\Gamma},\B{G}(\Omega))$ of all homomorphisms of the discrete group $\widehat{\Gamma}$ without any regularity conditions. We partition this set into two subsets
\[ \Hom_f(\widehat{\Gamma},\B{G}(\Omega)) = \set{\widehat{\psi}~:~\abs{\widehat{\psi}(\widehat{\Gamma})} < \infty}, \quad \Hom_\infty(\widehat{\Gamma},\B{G}(\Omega)) = \set{\widehat{\psi}~:~\abs{\widehat{\psi}(\widehat{\Gamma})} = \infty}. \]
We use the same notation $\Hom_f(\Gamma,\B{G}(\Omega))$ and $\Hom_\infty(\Gamma,\B{G}(\Omega))$ for $\Gamma$. For each $w \in \Cal{V}$, we define
\[ \Hom_c(\widehat{\Gamma},\B{G}(\Omega_w)) = \set{\widehat{\psi}\in \Hom(\widehat{\Gamma},\B{G}(\Omega))~:~\widehat{\psi} \text{ is continuous with respect to } T_w} \]
and
\[ \Hom_c(\widehat{\Gamma},\B{G}(\Omega)) = \bigcup_{w \in \Cal{V}} \Hom_c(\widehat{\Gamma},\B{G}(\Omega_w)). \]

\begin{lemma}\label{L:01}
Fix $\widehat{\psi} \in \Hom(\widehat{\Gamma},\B{G}(\Omega))$ and let $\Cal{V}_{\widehat{\psi}}$ denote the set of $w \in \Cal{V}$ where $\widehat{\psi} \in \Hom_c(\widehat{\Gamma},\B{G}(\Omega_w))$.
\begin{itemize}
\item[(1)]
If $\widehat{\psi}$ has finite image, then $\Cal{V}_{\widehat{\psi}} = \Cal{V}$.
\item[(2)]
If $\widehat{\psi}$ has infinite image, then there is at most one $v \in \mathrm{P} \cup \set{\infty}$ with $\Cal{V}_{\widehat{\psi}} \cap \Cal{V}_v \ne \emptyset$, and $v \ne \infty$.
\end{itemize}
\end{lemma}

\begin{proof}
For (1), the kernel of $\widehat{\psi}$ has finite index in $\widehat{\Gamma}$ and so is open by \cite{NS}. Hence $\widehat{\psi}$ is continuous for any topology on $\B{G}(\Omega)$. For (2), we have $\Cal{V}_{\widehat{\psi}} \cap \Cal{V}_\infty = \emptyset$ by Lemma \ref{L:Compact} (1). Assume that $w,w' \in \Cal{V}_{\widehat{\psi}}$ with $w \mid p$ and $w' \mid p'$ for primes $p \ne p'$. By Lemma \ref{L:Compact} (2), there is an open subgroup $U \leq \widehat{\Gamma}$ such that $\widehat{\psi}(U)$ is a pro--$p$ group in the topology from $T_w$ and a pro--$p'$ group in the topology from $T_{w'}$. Both of these topologies make $\widehat{\psi}(U)$ a compact Hausdorff group for which $\widehat{\psi}\colon U \to \widehat{\psi}(U)$ is continuous. Hence both are the quotient topology from $U$ and so they are equal. As a group that is both pro--$p$ and pro--$p'$ is trivial, $\widehat{\psi}$ has finite image.
\end{proof}

From this lemma, we see that
\[ \Hom_f(\widehat{\Gamma},\B{G}(\Omega)) \subset \Hom_c(\widehat{\Gamma},\B{G}(\Omega_w)) \]
for all $w \in \Cal{V}$, with equality when $w \mid \infty$, and
\[ \Hom_f(\widehat{\Gamma},\B{G}(\Omega)) = \Hom_c(\widehat{\Gamma},\B{G}(\Omega_w)) \cap \Hom_c(\widehat{\Gamma},\B{G}(\Omega_{w'})) \]
whenever $w,w' \in \Cal{V}$ lie over distinct elements of $\mathrm{P} \cup \set{\infty}$. For $w \in \Cal{V}$ and $p \in \mathrm{P}$, define
\[ \Hom_{c,\infty}(\widehat{\Gamma},\B{G}(\Omega_w)) = \Hom_c(\widehat{\Gamma},\B{G}(\Omega_w)) - \Hom_f(\widehat{\Gamma},\B{G}(\Omega)), \quad \Hom_{c,\infty}^{(p)}(\widehat{\Gamma},\B{G}(\Omega)) = \bigcup_{w \mid p} \Hom_{c,\infty}(\widehat{\Gamma},\B{G}(\Omega_w)) \]
and
\[ \Hom_{c,\infty}(\widehat{\Gamma},\B{G}(\Omega)) = \Hom_c(\widehat{\Gamma},\B{G}(\Omega)) - \Hom_f(\widehat{\Gamma},\B{G}(\Omega)). \]
Finally, let
\[ \Hom_{dc}(\widehat{\Gamma},\B{G}(\Omega)) = \Hom(\widehat{\Gamma},\B{G}(\Omega)) - \Hom_c(\widehat{\Gamma},\B{G}(\Omega)). \]
By Lemma \ref{L:01}, the sets $\Hom_{c,\infty}^{(p)}(\widehat{\Gamma},\B{G}(\Omega))$ are pairwise disjoint for distinct $p \in \mathrm{P}$ and so
\[ \Hom(\widehat{\Gamma},\B{G}(\Omega)) = \Hom_f(\widehat{\Gamma},\B{G}(\Omega)) \cup \paren{\bigcup_{p \in \mathrm{P}} \Hom_{c,\infty}^{(p)}(\widehat{\Gamma},\B{G}(\Omega))} \cup \Hom_{dc}(\widehat{\Gamma},\B{G}(\Omega)) \]
is a partitioning. The union of the first two sets is $\Hom_c(\widehat{\Gamma},\B{G}(\Omega))$.

\begin{rem}\label{R:DC}
The set $\Hom_{dc}(\widehat{\Gamma},\B{G}(\Omega))$ can be non-empty. The group $\widehat{\Z}/\Z$ is a non-trivial, torsion-free, divisible group and so there exist non-trivial homomorphisms $\widehat{\Z} \to \Omega^\times = \GL(1,\Omega)$ that are trivial on $\Z$. By Lemma \ref{L:MetricGroupLemma} (1), such a homomorphism is not continuous with respect to $T_w$ for any $w \in \Cal{V}$.
\end{rem}

\subsection{Linear Representations of $\Gamma$, $\Hom$--spaces, and Character Spaces}\label{SS:Char}

Recall that, for $w \in \Cal{V}_f$, a homomorphism $\psi \in \Hom(\Gamma,\B{G}(\Omega))$ is bounded at $w$ if $\psi(\Gamma)$ has compact closure in $\B{G}(\Omega_w)$ and that $\Hom_b(\Gamma,\B{G}(\Omega_w))$ denotes the subset of homomorphisms that are bounded at $w$. We set $\Hom_{b,\infty}(\Gamma,\B{G}(\Omega_w)) = \Hom_b(\Gamma,\B{G}(\Omega_w)) \cap \Hom_\infty(\Gamma,\B{G}(\Omega))$. As $\Omega_w$ is not locally compact, this is a priori stronger than asking that $\norm{\psi(\gamma)}_w$ be bounded on $\Gamma$.

\begin{lemma}\label{L:0Basic}
For $\psi \in \Hom(\Gamma,\B{G}(\Omega))$ and $w \in \Cal{V}_f$, the following are equivalent.
\begin{itemize}
\item[(1)]
$\psi \in \Hom_b(\Gamma,\B{G}(\Omega_w))$.
\item[(2)]
$\psi \in \Hom_{c,pro}(\Gamma,\B{G}(\Omega_w))$.
\item[(3)]
There exists $g \in \GL(n,\Omega)$ such that $g\psi(\Gamma)g^{-1} \leq \GL(n,\mathcal{O}_w)$.
\end{itemize}
In contrast, for $w \in \Cal{V}_\infty$, we have $\Hom_{c,pro}(\Gamma,\B{G}(\Omega_w)) = \Hom_f(\Gamma,\B{G}(\Omega))$.
\end{lemma}

\begin{proof}
Let $w \mid p$. If (1) holds, the closure of $\psi(\Gamma)$ is profinite by Lemma \ref{L:Compact} (2) and every homomorphism from $\Gamma$ to a profinite group is continuous with respect to $T_{pro}$. Hence (2) holds. Also, (1) implies (3) by Lemma \ref{L:Compact} (2). Assume (2) and for $0 < \eps < 1$, let $\mathrm{K}_\eps$ be the open subgroup of $g \in \GL(n,\mathcal{O}_w)$ with $\norm{g-1}_w \leq \eps$. By (2), $\psi^{-1}(\mathrm{K}_\eps)$ has finite index in $\Gamma$ and so $\psi(\Gamma)$ is contained in finitely many cosets of $\mathrm{K}_\eps$. Taking $\eps = 1/2$, we see there is a constant $C$ with $\norm{\psi(\gamma)}_w \leq C$ for all $\gamma \in \Gamma$. For general $\eps$, each coset $\psi(\gamma)\mathrm{K}_\eps$ has diameter at most $C\eps$ for the complete metric $\max\set{\norm{g - h}_w,\norm{g^{-1} - h^{-1}}_w}$ on $\GL(n,\Omega_w)$. Hence $\psi(\Gamma)$ is totally bounded and so has compact closure. This is (1). Assume (3). As (1) is invariant under conjugation in $\GL(n,\Omega)$, we can assume that $\psi(\Gamma) \leq \GL(n,\mathcal{O}_w)$. Let $R \subset \mathcal{O}_w$ be the subring generated by the coefficients of $\psi(\gamma^{\pm 1})$ as $\gamma$ ranges over a finite generating set for $\Gamma$ so that $\psi(\Gamma) \leq \GL(n,R)$. We claim that the closure $\overline{R}$ of $R$ in $\Omega_w$ is compact. Fix $k \geq 1$. Each of the finitely many generators $x$ of $R$ is congruent modulo $p^k\mathcal{O}_w$ to some $y \in \mathcal{O}_w$ that is algebraic, and hence integral, over $\Z_p$. Consequently, the image of $R$ in $\mathcal{O}_w/p^k\mathcal{O}_w$ is contained in the image of a finitely generated $\Z_p$--module and so is finite. Hence $R$ is totally bounded and $\overline{R}$ is compact. The set of $g$ with coefficients in $\overline{R}$ and $\abs{\det g}_w = 1$ is then a compact subset of $\GL(n,\mathcal{O}_w)$ that contains $\psi(\Gamma)$. This is (1). Finally, let $w \mid \infty$. Homomorphisms with finite image are continuous with respect to $T_{pro}$. Conversely, taking $V$ as in the proof of Lemma \ref{L:Compact} (1), if $\psi \in \Hom_{c,pro}(\Gamma,\B{G}(\Omega_w))$, then $\psi^{-1}(V)$ contains a finite index subgroup $\Lambda$ and $\psi(\Lambda)$ is trivial.
\end{proof}

We can endow $\Hom(\Gamma,\B{G}(\Omega))$ with a topology induced by $T_w$ for $w \in \Cal{V}$ as follows. Given a presentation sequence
\[ 1 \longrightarrow N \longrightarrow F_r \longrightarrow \Gamma \longrightarrow 1, \]
where $F_r$ is a free group of rank $r$, we have an induced injective map $\Hom(\Gamma,\B{G}(\Omega)) \to \Hom(F_r,\B{G}(\Omega))$. Fixing a free basis for $F_r$, we can identify $\Hom(F_r,\B{G}(\Omega))$ with $(\B{G}(\Omega))^r$. We give $\Hom(F_r,\B{G}(\Omega))$ the product topology where each factor is $\B{G}(\Omega_w)$. We then endow $\Hom(\Gamma,\B{G}(\Omega))$ with the subspace topology via the induced map and write $\Hom(\Gamma,\B{G}(\Omega_w))$ for this topological space. This topology is independent of the choice of the presentation sequence for $\Gamma$ and the choice of a free basis for $F_r$. Using the Zariski topology instead, $\Hom(\Gamma,\B{G}(\Omega))$ is the set of $\Omega$--points of an affine variety (see \cite{LM}). We record a few facts about bounded representations. Part (2) of the next lemma and its proof via Noether normalization are taken from \cite[Lemma 4.2]{BMRS1}, where they are given for $\B{G} = \SL_2$.

\begin{lemma}\label{L:Basic}
\quad
\begin{itemize}
\item[(1)]
Let $w \in \Cal{V}_f$. Then $\Hom_b(\Gamma,\B{G}(\Omega_w))$ is open in $\Hom(\Gamma,\B{G}(\Omega_w))$. Moreover, if $0 < \eps < 1$ and $\psi,\psi' \in \Hom(\Gamma,\GL(n,\Omega))$ satisfy $\psi(\Gamma) \leq \GL(n,\mathcal{O}_w)$ and $\norm{\psi'(\gamma) - \psi(\gamma)}_w \leq \eps$ for all $\gamma$ in a finite generating set for $\Gamma$, then $\psi'(\Gamma) \leq \GL(n,\mathcal{O}_w)$ and $\norm{\psi'(\gamma) - \psi(\gamma)}_w \leq \eps$ for all $\gamma \in \Gamma$.
\item[(2)]
For any finite set $S \subset \Hom(\Gamma,\B{G}(\Omega))$, there is a cofinite subset $\mathrm{P}_S \subset \mathrm{P}$ such that for each $p \in \mathrm{P}_S$, there exists $w \in \Cal{V}_p$ with $S \subset \Hom_b(\Gamma,\B{G}(\Omega_w))$.
\item[(3)]
\[ \Hom(\Gamma,\B{G}(\Omega)) = \bigcup_{w \in \Cal{V}_f} \Hom_b(\Gamma,\B{G}(\Omega_w)). \]
\end{itemize}
\end{lemma}

\begin{proof}
For (1), note that for a generator $\gamma$, we have $\psi'(\gamma) = \psi(\gamma)(1+\delta)$ with $\norm{\delta}_w \leq \eps$. Hence $\psi'(\gamma) \in \GL(n,\mathcal{O}_w)$ and $\norm{\psi'(\gamma)^{-1} - \psi(\gamma)^{-1}}_w \leq \eps$. For $a,a',b,b'$ with coefficients in $\mathcal{O}_w$, we have
\[ \norm{ab - a'b'}_w = \norm{(a-a')b + a'(b-b')}_w \leq \max\set{\norm{a-a'}_w,\norm{b-b'}_w}, \]
and so the estimate for generators extends to all of $\Gamma$. Given $\psi \in \Hom_b(\Gamma,\B{G}(\Omega_w))$, take $g \in \GL(n,\Omega)$ as in Lemma \ref{L:0Basic} (3). As conjugation by $g$ is a homeomorphism of $\GL(n,\Omega_w)$, the set of $\psi' \in \Hom(\Gamma,\B{G}(\Omega))$ with $\norm{g\psi'(\gamma)g^{-1} - g\psi(\gamma)g^{-1}}_w \leq \eps$ for all $\gamma$ in a finite generating set is an open neighborhood of $\psi$ in $\Hom(\Gamma,\B{G}(\Omega_w))$. Each such $\psi'$ satisfies Lemma \ref{L:0Basic} (3) and so is bounded at $w$. For (2), let $R \subset \Omega$ be the subring generated by the coefficients of $\psi(\gamma^{\pm 1})$ as $\psi$ ranges over $S$ and $\gamma$ ranges over a finite generating set for $\Gamma$. As $R$ is a finitely generated domain of characteristic $0$, by Noether normalization there exist an integer $m \geq 1$ and $t_1,\dots,t_d \in R$ that are algebraically independent over $\Q$ such that $R[1/m]$ is integral over $\Z[1/m][t_1,\dots,t_d]$. Let $\mathrm{P}_S$ be the set of primes that do not divide $m$ and fix $p \in \mathrm{P}_S$. Since $\C_p$ has infinite transcendence degree over $\Q$, there is a field embedding $\Q(t_1,\dots,t_d) \to \C_p$ that sends each $t_j$ into the valuation ring of $\C_p$. As $\Omega$ and $\C_p$ are algebraically closed of the same transcendence degree over $\Q$, this embedding extends to a field isomorphism $\sigma\colon \Omega \to \C_p$. Let $w \in \Cal{V}_p$ be given by $\abs{x}_w = \abs{\sigma(x)}_p$. By construction, $\Z[1/m][t_1,\dots,t_d] \subset \mathcal{O}_w$ and since $\mathcal{O}_w$ is integrally closed in $\Omega$, we have $R \subset \mathcal{O}_w$. Hence $\psi(\Gamma) \leq \GL(n,\mathcal{O}_w)$ for all $\psi \in S$ and so $S \subset \Hom_b(\Gamma,\B{G}(\Omega_w))$ by Lemma \ref{L:0Basic}. Finally, (3) follows from (2).
\end{proof}

\begin{rem}
$\Hom_b(\Gamma,\B{G}(\Omega_w))$ can be a proper subset of $\Hom(\Gamma,\B{G}(\Omega))$ and can depend on the prime under $w$. Take $\Gamma = \SL(n,\Z[1/p])$ with $n \geq 2$ and $\B{G} = \SL_n$. The inclusion $\SL(n,\Z[1/p]) \to \SL(n,\Omega)$ is bounded at $w \in \Cal{V}_f$ if and only if $w \nmid p$.
\end{rem}

We next define the character spaces when $\B{G}$ is reductive. For $k \geq 1$, let $\Omega[\B{G}^k]^{\B{G}}$ denote the ring of regular functions on $\B{G}^k$ that are invariant under simultaneous conjugation. We say that $\psi,\psi' \in \Hom(\Gamma,\B{G}(\Omega))$ are \textbf{equivalent} if
\[ f(\psi(\gamma_1),\dots,\psi(\gamma_k)) = f(\psi'(\gamma_1),\dots,\psi'(\gamma_k)) \]
for all $k \geq 1$, all $\gamma_1,\dots,\gamma_k \in \Gamma$, and all $f \in \Omega[\B{G}^k]^{\B{G}}$. We denote the set of equivalence classes by $\X(\Gamma,\B{G}(\Omega))$ and the class of $\psi$ by $[\psi]$. When $\Gamma$ is finitely generated, $\X(\Gamma,\B{G}(\Omega))$ is the set of $\Omega$--points of the GIT quotient of $\Hom(\Gamma,\B{G}(\Omega))$ by $\B{G}$ and hence is the set of $\Omega$--points of an affine variety (see \cite{LM}). We say that $\psi$ is \textbf{completely reducible} if the Zariski closure of $\psi(\Gamma)$ is reductive. As $\Omega$ has characteristic $0$, this holds if and only if $\psi(\Gamma)$ acts completely reducibly on $\Omega^n$. By \cite{Rich}, each class contains a completely reducible homomorphism and such a homomorphism is unique up to conjugation by $\B{G}(\Omega)$. The map $\iota^\star$ respects equivalence and so induces $\overline{\iota^\star}\colon \X(\widehat{\Gamma},\B{G}(\Omega)) \to \X(\Gamma,\B{G}(\Omega))$. We denote the images of $\Hom_f$, $\Hom_b$, and $\Hom_c$ in the corresponding character space by $\X_f$, $\X_b$, and $\X_c$. For instance,
\[ \X_f(\Gamma,\B{G}(\Omega)), \X_b(\Gamma,\B{G}(\Omega_w)) \subset \X(\Gamma,\B{G}(\Omega)), \quad \X_c(\widehat{\Gamma},\B{G}(\Omega_w)) \subset \X_c(\widehat{\Gamma},\B{G}(\Omega)) \subset \X(\widehat{\Gamma},\B{G}(\Omega)). \]
We denote the complement of $\X_f$ in $\X$, $\X_b$, or $\X_c$ by $\X_\infty$, $\X_{b,\infty}$, or $\X_{c,\infty}$. As a homomorphism with finite image is completely reducible, $[\psi] \in \X_f(\Gamma,\B{G}(\Omega))$ if and only if the completely reducible homomorphisms in $[\psi]$ have finite image. In particular, the class of a completely reducible homomorphism with infinite image lies in $\X_\infty(\Gamma,\B{G}(\Omega))$. By Lemma \ref{L:Basic} (3), when $\B{G}$ is reductive, we have
\[ \X(\Gamma,\B{G}(\Omega)) = \bigcup_{w \in \Cal{V}_f} \X_b(\Gamma,\B{G}(\Omega_w)). \]

\subsection{Relating the $\Hom$--spaces of $\Gamma$ and $\widehat{\Gamma}$}

In this subsection, we prove Theorem \ref{T:MainHom} and Theorem \ref{T:MainChar}. For $\B{G} = \SL_2$, with $\overline{\Q_p}$ in place of $\Omega_w$, the bijection in Theorem \ref{T:MainHom} (2) is \cite[Lemma 4.3]{BMRS1}.

\begin{proof}[Proof of Theorem \ref{T:MainHom}]
For (2), the restriction of $\iota^\star$ to $\Hom_c(\widehat{\Gamma},\B{G}(\Omega_w))$ is injective by Lemma \ref{L:MetricGroupLemma} (1). By Lemma \ref{L:MetricGroupLemma} (2), its image is the set of $\psi \in \Hom_{c,pro}(\Gamma,\B{G}(\Omega_w))$ such that $\psi(\Gamma)$ has compact closure in $\B{G}(\Omega_w)$. By Lemma \ref{L:0Basic}, this set is $\Hom_b(\Gamma,\B{G}(\Omega_w))$ when $w \in \Cal{V}_f$ and is $\Hom_f(\Gamma,\B{G}(\Omega))$ when $w \mid \infty$. (1) now follows from (2) and Lemma \ref{L:Basic} (3). For (3), assume that $\psi$ has finite image and let $\widehat{\psi}$ be an element of the profinite packet of $\psi$. As $\widehat{\psi}$ is continuous with respect to $T_w$ for some $w \in \Cal{V}$ and $\iota(\Gamma)$ is dense in $\widehat{\Gamma}$, the image of $\widehat{\psi}$ is contained in the closure of the finite set $\psi(\Gamma)$ and so $\widehat{\psi}$ has finite image. By Lemma \ref{L:01} (1), every element of the packet is continuous with respect to $T_w$ for every $w \in \Cal{V}$. Hence the packet has at most one element by (2) and it is non-empty by (1). For (4), assume that $\psi$ has infinite image. By Lemma \ref{L:Basic} (2), for all but finitely many primes $p$ there exists $w \mid p$ such that $\psi$ is bounded at $w$ and, for such $w$, the packet contains an element of $\Hom_c(\widehat{\Gamma},\B{G}(\Omega_w))$ by (2). By Lemma \ref{L:01} (2), no element of the packet is continuous with respect to both $T_w$ and $T_{w'}$ when $w,w'$ lie over distinct primes. Hence the packet contains distinct elements for infinitely many primes.
\end{proof}

Given $\psi \in \Hom(\Gamma,\B{G}(\Omega))$, we define $\Cal{V}_\psi$ to be the set of $w \in \Cal{V}$ such that the profinite packet of $\psi$ contains an element of $\Hom_c(\widehat{\Gamma},\B{G}(\Omega_w))$. By Theorem \ref{T:MainHom} (2), this element is unique and, as in \S 1, we denote it by $\psi_w$. The profinite packet of $\psi$ is then $\set{\psi_w}_{w \in \Cal{V}_\psi}$. We have $\Cal{V}_\psi = \Cal{V}$ when $\psi$ has finite image. Otherwise, $\Cal{V}_\psi$ is the set of $w \in \Cal{V}_f$ such that $\psi$ is bounded at $w$. We define an equivalence relation $\sim_\Gamma$ on $\Hom_c(\widehat{\Gamma},\B{G}(\Omega))$ by $\widehat{\psi} \sim_\Gamma \widehat{\lambda}$ if and only if $\widehat{\psi} \circ \iota = \widehat{\lambda} \circ \iota$. The profinite packets are the equivalence classes of $\sim_\Gamma$.

We next show that the bijections in Theorem \ref{T:MainHom} (2) are homeomorphisms. We give $\Hom_c(\widehat{\Gamma},\B{G}(\Omega_w))$ the compact-open topology, which is the topology of uniform convergence on $\widehat{\Gamma}$.

\begin{lemma}\label{L:1}
For $w \in \Cal{V}_f$, the bijection
\[ \iota^\star\colon \Hom_c(\widehat{\Gamma},\B{G}(\Omega_w)) \longrightarrow \Hom_b(\Gamma,\B{G}(\Omega_w)) \]
from Theorem \ref{T:MainHom} (2) is a homeomorphism where the target has the subspace topology from $\Hom(\Gamma,\B{G}(\Omega_w))$.
\end{lemma}

\begin{proof}
The map $\iota^\star$ is continuous since uniform convergence on $\widehat{\Gamma}$ implies convergence on a finite generating set for $\Gamma$. For the continuity of the inverse at $\psi \in \Hom_b(\Gamma,\B{G}(\Omega_w))$, after conjugating in $\GL(n,\Omega)$, we can assume $\psi(\Gamma) \leq \GL(n,\mathcal{O}_w)$ by Lemma \ref{L:0Basic}. By Lemma \ref{L:Basic} (1), if $\psi'$ is within $\eps$ of $\psi$ on a finite generating set, then it is within $\eps$ of $\psi$ on $\Gamma$. As $\iota(\Gamma)$ is dense in $\widehat{\Gamma}$, the continuous extensions of $\psi', \psi$ are within $\eps$ on $\widehat{\Gamma}$.
\end{proof}

We now turn to the character spaces and assume that $\B{G}$ is reductive. We have the commutative diagram
\[ \begin{tikzcd} \Hom_c(\widehat{\Gamma},\B{G}(\Omega)) \arrow[rr,"\iota^\star"] \arrow[dd] & & \Hom(\Gamma,\B{G}(\Omega))  \arrow[dd] \\ & & \\ \X_c(\widehat{\Gamma},\B{G}(\Omega)) \arrow[rr,"\overline{\iota^\star}"'] & & \X(\Gamma,\B{G}(\Omega))  \end{tikzcd} \]

\begin{proof}[Proof of Theorem \ref{T:MainChar}]
For (2), let $w \in \Cal{V}_f$. As $\iota^\star$ maps $\Hom_c(\widehat{\Gamma},\B{G}(\Omega_w))$ onto $\Hom_b(\Gamma,\B{G}(\Omega_w))$ by Theorem \ref{T:MainHom} (2), the image of $\X_c(\widehat{\Gamma},\B{G}(\Omega_w))$ under $\overline{\iota^\star}$ is $\X_b(\Gamma,\B{G}(\Omega_w))$. For injectivity, take $\widehat{\psi},\widehat{\lambda} \in \Hom_c(\widehat{\Gamma},\B{G}(\Omega_w))$ such that $\widehat{\psi} \circ \iota$ and $\widehat{\lambda} \circ \iota$ are equivalent. For $k \geq 1$ and $f \in \Omega[\B{G}^k]^{\B{G}}$, the functions on $\widehat{\Gamma}^k$ given by
\[ (g_1,\dots,g_k) \longmapsto f(\widehat{\psi}(g_1),\dots,\widehat{\psi}(g_k)), \quad (g_1,\dots,g_k) \longmapsto f(\widehat{\lambda}(g_1),\dots,\widehat{\lambda}(g_k)) \]
are continuous as maps to $\Omega_w$ and agree on the dense subset $\iota(\Gamma)^k$. Hence they are equal and so $\widehat{\psi}$ and $\widehat{\lambda}$ are equivalent. (1) now follows from (2) and Lemma \ref{L:Basic} (3).

For (3), let $\chi$ be the character of a homomorphism $\psi$ with finite image and let $\widehat{\psi}$ be the unique element of the profinite packet of $\psi$, which has finite image by Theorem \ref{T:MainHom} (3). Then $[\widehat{\psi}]$ is in the profinite packet of $\chi$. Let $\widehat{\chi}$ be any element of the profinite packet of $\chi$, so that $\widehat{\chi}$ is the class of some $\widehat{\lambda} \in \Hom_c(\widehat{\Gamma},\B{G}(\Omega_w))$ with $w \in \Cal{V}$. If $w \mid \infty$, then $\widehat{\lambda}$ has finite image by Lemma \ref{L:Compact} (1) and so is continuous with respect to $T_{w'}$ for every $w' \in \Cal{V}$ by Lemma \ref{L:01} (1). Hence we can assume that $w \in \Cal{V}_f$. As $\widehat{\psi}$ has finite image, $[\widehat{\psi}]$ also lies in $\X_c(\widehat{\Gamma},\B{G}(\Omega_w))$, and so $\widehat{\chi} = [\widehat{\psi}]$ by (2).

For (4), assume that $\chi$ is not the character of a homomorphism with finite image. By Lemma \ref{L:Basic} (2), for all but finitely many primes $p$ there exists $w \mid p$ with $\chi \in \X_b(\Gamma,\B{G}(\Omega_w))$ and, for such $w$, the packet contains an element of $\X_c(\widehat{\Gamma},\B{G}(\Omega_w))$ by (2). Assume that an element of the packet is the character of both $\widehat{\psi} \in \Hom_c(\widehat{\Gamma},\B{G}(\Omega_w))$ and $\widehat{\psi}' \in \Hom_c(\widehat{\Gamma},\B{G}(\Omega_{w'}))$ with $w \mid p$ and $w' \mid p'$ for primes $p \ne p'$. As the restriction of the trace to $\B{G}$ lies in $\Omega[\B{G}]^{\B{G}}$, the homomorphisms $\widehat{\psi}$ and $\widehat{\psi}'$ have the same trace function on $\widehat{\Gamma}$, and so their semisimplifications as representations of the discrete group $\widehat{\Gamma}$ on $\Omega^n$ are conjugate in $\GL(n,\Omega)$. The semisimplification of $\widehat{\psi}$ is continuous with respect to $T_w$, since a composition series of $\Omega^n$ for $\widehat{\psi}(\widehat{\Gamma})$ gives a basis in which $\widehat{\psi}$ is block upper triangular and the semisimplification is its block diagonal part. Likewise, the semisimplification of $\widehat{\psi}'$ is continuous with respect to $T_{w'}$. As conjugation in $\GL(n,\Omega)$ is a homeomorphism of $\GL(n,\Omega_w)$, the semisimplification of $\widehat{\psi}'$ is continuous with respect to both $T_w$ and $T_{w'}$ and so has finite image by Lemma \ref{L:01} (2) applied to $\GL_n$. Its restriction to $\Gamma$ is a semisimple representation with finite image and the same trace function as the completely reducible homomorphisms in $\chi$. As the latter act semisimply on $\Omega^n$ and semisimple representations in characteristic $0$ are determined up to conjugation by their trace functions, they have finite image, which contradicts our assumption on $\chi$. It follows that the packet contains distinct elements for infinitely many primes.
\end{proof}

Given $\chi \in \X(\Gamma,\B{G}(\Omega))$, we define $\Cal{V}_\chi$ to be the set of $w \in \Cal{V}_f$ with $\chi \in \X_b(\Gamma,\B{G}(\Omega_w))$ and, for $w \in \Cal{V}_\chi$, we denote the unique element of $\X_c(\widehat{\Gamma},\B{G}(\Omega_w))$ that maps to $\chi$ under $\overline{\iota^\star}$ by $\chi_w$. As $\X_c(\widehat{\Gamma},\B{G}(\Omega))$ is the union of the sets $\X_c(\widehat{\Gamma},\B{G}(\Omega_w))$ for $w \in \Cal{V}_f$, the profinite packet of $\chi$ is $\set{\chi_w}_{w \in \Cal{V}_\chi}$. We record the following consequence of Theorem \ref{T:MainChar} for later use.

\begin{lemma}\label{L:FinInf}
The map $\overline{\iota^\star}$ restricts to a bijection $\X_f(\widehat{\Gamma},\B{G}(\Omega)) \to \X_f(\Gamma,\B{G}(\Omega))$ and, for each $w \in \Cal{V}_f$, to a bijection $\X_{c,\infty}(\widehat{\Gamma},\B{G}(\Omega_w)) \to \X_{b,\infty}(\Gamma,\B{G}(\Omega_w))$.
\end{lemma}

\begin{proof}
The map $\overline{\iota^\star}$ maps $\X_f(\widehat{\Gamma},\B{G}(\Omega))$ into $\X_f(\Gamma,\B{G}(\Omega))$. By Theorem \ref{T:MainChar} (3), the profinite packet of each $\chi \in \X_f(\Gamma,\B{G}(\Omega))$ is a single element of $\X_f(\widehat{\Gamma},\B{G}(\Omega))$, which gives the first bijection. As $\X_f(\widehat{\Gamma},\B{G}(\Omega)) \subset \X_c(\widehat{\Gamma},\B{G}(\Omega_w))$ and $\X_f(\Gamma,\B{G}(\Omega)) \subset \X_b(\Gamma,\B{G}(\Omega_w))$ for $w \in \Cal{V}_f$, the second bijection follows from the first and Theorem \ref{T:MainChar} (2).
\end{proof}

\begin{rem}
$\Aut(\Gamma)$ acts on both $\Hom_b(\Gamma,\B{G}(\Omega_w))$ and $\Hom_c(\widehat{\Gamma},\B{G}(\Omega_w))$ for each $w \in \Cal{V}_f$. The first action is through pre-composition of maps. The second action is given by pulling back the pre-composition action of $\Aut(\widehat{\Gamma})$ on $\Hom_c(\widehat{\Gamma},\B{G}(\Omega_w))$ via the induced map $\Aut(\Gamma) \to \Aut(\widehat{\Gamma})$; every $\varphi \in \Aut(\Gamma)$ has a unique (continuous) extension $\widehat{\varphi}\colon \widehat{\Gamma} \to \widehat{\Gamma}$. As $\widehat{\varphi} \circ \iota = \iota \circ \varphi$, we have $\iota^\star(\widehat{\psi} \circ \widehat{\varphi}) = \iota^\star(\widehat{\psi}) \circ \varphi$ and so the map $\Hom_c(\widehat{\Gamma},\B{G}(\Omega_w)) \to \Hom_b(\Gamma,\B{G}(\Omega_w))$ is $\Aut(\Gamma)$--equivariant with respect to these actions. The map $\X_c(\widehat{\Gamma},\B{G}(\Omega_w)) \to \X_b(\Gamma,\B{G}(\Omega_w))$ is also $\Out(\Gamma)$--equivariant where the actions are defined similarly. In fact, the map $\Hom_c(\widehat{\Gamma},\B{G}(\Omega)) \to \Hom(\Gamma,\B{G}(\Omega))$ is $\Aut(\Gamma)$--equivariant and the map $\X_c(\widehat{\Gamma},\B{G}(\Omega)) \to \X(\Gamma,\B{G}(\Omega))$ is $\Out(\Gamma)$--equivariant. Since every automorphism of the discrete group $\widehat{\Gamma}$ is continuous by \cite{NS}, the full group $\Aut(\widehat{\Gamma})$ acts on $\Hom(\widehat{\Gamma},\B{G}(\Omega))$ preserving each $\Hom_c(\widehat{\Gamma},\B{G}(\Omega_w))$.
\end{rem}

\section{Isomorphic Profinite Completions}

In this section, we prove Theorem \ref{T:Groth}, Corollary \ref{C:ProAlg}, and Theorem \ref{T:ProfEq}.

\subsection{Grothendieck Pairs and $\Hom$--spaces}\label{SS:Groth}

Assume that $\varphi\colon \Delta \to \Gamma$ is a homomorphism of finitely generated groups that induces an isomorphism $\varphi_\star\colon \widehat{\Delta} \to \widehat{\Gamma}$, so that $\varphi_\star \circ \iota_\Delta = \iota_\Gamma \circ \varphi$. As $\varphi_\star$ is a homeomorphism, for each $w \in \Cal{V}$, the induced map $(\varphi_\star)^\star$ restricts to a bijection from $\Hom_c(\widehat{\Gamma},\B{G}(\Omega_w))$ to $\Hom_c(\widehat{\Delta},\B{G}(\Omega_w))$. We get the following commutative diagram of $\Hom$--spaces.
\[ \begin{tikzcd} \Hom_c(\widehat{\Delta},\B{G}(\Omega)) \arrow[dd,"\iota_\Delta^\star"'] & & \Hom_c(\widehat{\Gamma},\B{G}(\Omega)) \arrow[ll,"(\varphi_\star)^\star"'] \arrow[dd,"\iota_\Gamma^\star"] \\ & & \\ \Hom(\Delta,\B{G}(\Omega)) & & \Hom(\Gamma,\B{G}(\Omega)) \arrow[ll,"\varphi^\star"] \end{tikzcd} \]

\subsubsection{Proof of Theorem \ref{T:Groth}}

We now prove Theorem \ref{T:Groth}. 

\begin{proof}[Proof of Theorem \ref{T:Groth}]
For (1), we first prove that $\varphi^\star$ is a bijection. Let $\psi_1,\psi_2 \in \Hom(\Gamma,\B{G}(\Omega))$ be such that $\varphi^\star(\psi_1) = \varphi^\star(\psi_2)$. By Lemma \ref{L:Basic} (2), there exists $w \in \Cal{V}_f$ such that $\psi_1,\psi_2$ are both bounded at $w$. By the commutativity of the diagram, $(\varphi_\star)^\star(\psi_{1,w})$ and $(\varphi_\star)^\star(\psi_{2,w})$ are elements of $\Hom_c(\widehat{\Delta},\B{G}(\Omega_w))$ with the same image under $\iota_\Delta^\star$. By Theorem \ref{T:MainHom} (2), they are equal and as $(\varphi_\star)^\star$ is a bijection, $\psi_{1,w} = \psi_{2,w}$. Hence $\psi_1 = \psi_2$ and $\varphi^\star$ is injective. For surjectivity, take $\tau \in \Hom(\Delta,\B{G}(\Omega))$ and $w \in \Cal{V}_\tau$. Then $\psi = \iota_\Gamma^\star(((\varphi_\star)^\star)^{-1}(\tau_w))$ satisfies $\varphi^\star(\psi) = \iota_\Delta^\star(\tau_w) = \tau$ and hence $\varphi^\star$ is onto. By the commutativity of the diagram, $(\varphi_\star)^\star$ maps the profinite packet of $\psi$ into the profinite packet of $\varphi^\star(\psi)$. Conversely, if $\widehat{\tau}$ is in the profinite packet of $\varphi^\star(\psi)$, then $\widehat{\psi}' = ((\varphi_\star)^\star)^{-1}(\widehat{\tau})$ is in the profinite packet of $\psi' = \iota_\Gamma^\star(\widehat{\psi}')$. As $\varphi^\star(\psi') = \iota_\Delta^\star(\widehat{\tau}) = \varphi^\star(\psi)$, we have $\psi' = \psi$. For (2), by (1) and since $(\varphi_\star)^\star$ maps $\Hom_c(\widehat{\Gamma},\B{G}(\Omega_w))$ onto $\Hom_c(\widehat{\Delta},\B{G}(\Omega_w))$, we have $w \in \Cal{V}_\psi$ if and only if $w \in \Cal{V}_\tau$, in which case $\tau_w = (\varphi_\star)^\star(\psi_w)$. Hence $\psi$ is bounded at $w$ if and only if $\tau$ is bounded at $w$ by Theorem \ref{T:MainHom} (2). In this case, as $\psi_w$ is continuous with compact image and $\iota_\Gamma(\Gamma)$ is dense in $\widehat{\Gamma}$, the closure of $\psi(\Gamma)$ in $\B{G}(\Omega_w)$ is $\psi_w(\widehat{\Gamma})$, and likewise the closure of $\tau(\Delta)$ is $\tau_w(\widehat{\Delta}) = \psi_w(\varphi_\star(\widehat{\Delta})) = \psi_w(\widehat{\Gamma})$. As every homomorphism is bounded at some $w \in \Cal{V}_f$ and Zariski closed subsets of $\B{G}(\Omega)$ are closed in $\B{G}(\Omega_w)$, it follows that $\tau(\Delta)$ and $\psi(\Gamma)$ have the same Zariski closure and that $\tau(\Delta)$ is finite if and only if $\psi(\Gamma)$ is finite. For (3), $\varphi^\star$ is given by evaluating words in a generating set for $\Gamma$ and so is a morphism. On $\Hom_b(\Gamma,\B{G}(\Omega_w))$, we have $\varphi^\star = \iota_\Delta^\star \circ (\varphi_\star)^\star \circ (\iota_\Gamma^\star)^{-1}$ by the commutativity of the diagram, which is a composition of homeomorphisms by Lemma \ref{L:1}. For (4), assume that $\B{G}$ is reductive. The maps $\varphi^\star$ and $(\varphi_\star)^\star$ respect equivalence and so the diagram induces a commutative diagram of character spaces. That is, we have $\overline{\iota_\Delta^\star} \circ (\varphi_\star)^\star = \varphi^\star \circ \overline{\iota_\Gamma^\star}$ on $\X_c(\widehat{\Gamma},\B{G}(\Omega))$. The map $\varphi^\star$ on character spaces is induced by the $\B{G}$--equivariant morphism in (3) and so is a morphism, and it is surjective by (1). The map $(\varphi_\star)^\star$ is a bijection from $\X(\widehat{\Gamma},\B{G}(\Omega))$ to $\X(\widehat{\Delta},\B{G}(\Omega))$ which maps $\X_c(\widehat{\Gamma},\B{G}(\Omega_w))$ onto $\X_c(\widehat{\Delta},\B{G}(\Omega_w))$ for each $w \in \Cal{V}$. For the injectivity of $\varphi^\star$, take $\chi_1,\chi_2 \in \X(\Gamma,\B{G}(\Omega))$ with $\varphi^\star(\chi_1) = \varphi^\star(\chi_2)$. By Lemma \ref{L:Basic} (2), there exists $w \in \Cal{V}_f$ with $\chi_1,\chi_2 \in \X_b(\Gamma,\B{G}(\Omega_w))$. Then $(\varphi_\star)^\star(\chi_{1,w})$ and $(\varphi_\star)^\star(\chi_{2,w})$ are elements of $\X_c(\widehat{\Delta},\B{G}(\Omega_w))$ with the same image under $\overline{\iota_\Delta^\star}$. By Theorem \ref{T:MainChar} (2), they are equal and so $\chi_1 = \chi_2$. By (2), $\varphi^\star$ maps $\Hom_b(\Gamma,\B{G}(\Omega_w))$ onto $\Hom_b(\Delta,\B{G}(\Omega_w))$ and so maps $\X_b(\Gamma,\B{G}(\Omega_w))$ onto $\X_b(\Delta,\B{G}(\Omega_w))$ for each $w \in \Cal{V}_f$. The assertion on profinite packets follows as in (1).
\end{proof}

\subsubsection{Proof of Corollary \ref{C:ProAlg}}

We first recall the pro-algebraic completion in the form we need; see Hochschild--Mostow \cite{HM} for the original construction and \cite{BLMM} for a treatment in the setting of finitely generated groups. Let $\Lambda$ be a group and $K \subset \Omega$ a subfield. Let $\Cal{R}_K(\Lambda)$ be the category whose objects are the pairs $(\B{H},\rho)$, where $\B{H}$ is a $K$--defined linear algebraic group and $\rho\colon \Lambda \to \B{H}(K)$ is a homomorphism whose image is Zariski dense in $\B{H}$, and whose morphisms $(\B{H}_1,\rho_1) \to (\B{H}_2,\rho_2)$ are the $K$--morphisms of algebraic groups $f\colon \B{H}_1 \to \B{H}_2$ with $f \circ \rho_1 = \rho_2$. Here, Zariski density in $\B{H}$ means that no non-zero $K$--regular function on $\B{H}$ vanishes on $\rho(\Lambda)$. As $\rho_1(\Lambda)$ is Zariski dense in $\B{H}_1$, there is at most one morphism between any two objects, and any two objects $(\B{H}_1,\rho_1),(\B{H}_2,\rho_2)$ receive a morphism from a third, namely the Zariski closure of the image of $\Lambda$ in $\B{H}_1 \times \B{H}_2$ under $(\rho_1,\rho_2)$. The \textbf{pro-algebraic completion} of $\Lambda$ over $K$ is the pro-algebraic group $\Lambda^{alg}_K = \varprojlim_{\Cal{R}_K(\Lambda)} \B{H}$, and the homomorphisms $\rho$ induce $\iota^{alg}_\Lambda\colon \Lambda \to \Lambda^{alg}_K(K)$. By construction, every homomorphism from $\Lambda$ to the $K$--points of a $K$--defined linear algebraic group factors uniquely through $\iota^{alg}_\Lambda$, where morphisms out of $\Lambda^{alg}_K$ are morphisms of pro-objects. A homomorphism $\varphi\colon \Delta \to \Gamma$ induces a morphism $\varphi^{alg}\colon \Delta^{alg}_K \to \Gamma^{alg}_K$ with $\varphi^{alg} \circ \iota^{alg}_\Delta = \iota^{alg}_\Gamma \circ \varphi$, since for each $(\B{H},\rho)$ in $\Cal{R}_K(\Gamma)$, the Zariski closure of $\rho(\varphi(\Delta))$ in $\B{H}$ is a $K$--defined closed subgroup $\B{H}'$ and $(\B{H}',\rho \circ \varphi)$ is an object of $\Cal{R}_K(\Delta)$.

\begin{proof}[Proof of Corollary \ref{C:ProAlg}]
Let $\psi \in \Hom(\Gamma,\B{G}(\Omega))$ and $\tau = \varphi^\star(\psi)$. If $\psi(\Gamma) \leq \B{G}(K)$, then $\tau(\Delta) = \psi(\varphi(\Delta)) \leq \B{G}(K)$. Conversely, assume that $\tau(\Delta) \leq \B{G}(K)$. As $\B{G}$ and its embedding in $\GL_n$ are $K$--defined, the group $\Aut(\Omega/K)$ acts on $\B{G}(\Omega)$ and, for $\alpha \in \Aut(\Omega/K)$, we have $\varphi^\star(\alpha \circ \psi) = \alpha \circ \tau = \tau$. By the injectivity of $\varphi^\star$ in Theorem \ref{T:Groth} (1), $\alpha \circ \psi = \psi$ for all $\alpha \in \Aut(\Omega/K)$. As $\Omega$ is algebraically closed of characteristic $0$, the fixed field of $\Aut(\Omega/K)$ is $K$, and so $\psi(\Gamma) \leq \B{G}(K)$. This proves the first assertion of (1), and the second follows from it and the bijectivity of $\varphi^\star$. For (2), let $(\B{H},\rho)$ be an object of $\Cal{R}_K(\Gamma)$. By Theorem \ref{T:Groth} (2) applied to $\B{H}$, the subgroups $\rho(\varphi(\Delta))$ and $\rho(\Gamma)$ have the same Zariski closure in $\B{H}(\Omega)$. Hence a $K$--regular function on $\B{H}$ that vanishes on $\rho(\varphi(\Delta))$ vanishes on $\rho(\Gamma)$ and so is zero. Thus $(\B{H},\rho \circ \varphi)$ is an object of $\Cal{R}_K(\Delta)$, and $(\B{H},\rho) \mapsto (\B{H},\rho \circ \varphi)$ defines a functor $\varphi^\sharp\colon \Cal{R}_K(\Gamma) \to \Cal{R}_K(\Delta)$ that is the identity on the underlying algebraic groups and morphisms. We claim that $\varphi^\sharp$ is an isomorphism of categories. Given an object $(\B{H},\tau)$ of $\Cal{R}_K(\Delta)$, by (1) applied to $\B{H}$, there is a unique $\psi \in \Hom(\Gamma,\B{H}(K))$ with $\tau = \varphi^\star(\psi)$. By Theorem \ref{T:Groth} (2), the Zariski closure of $\psi(\Gamma)$ in $\B{H}(\Omega)$ contains $\tau(\Delta)$, and so a $K$--regular function vanishing on $\psi(\Gamma)$ vanishes on $\tau(\Delta)$ and is zero. Hence $(\B{H},\psi)$ is an object of $\Cal{R}_K(\Gamma)$ and $\varphi^\sharp$ is bijective on objects. Given objects $(\B{H}_i,\rho_i)$ of $\Cal{R}_K(\Gamma)$ and a $K$--morphism $f\colon \B{H}_1 \to \B{H}_2$ with $f \circ \rho_1 \circ \varphi = \rho_2 \circ \varphi$, we have $\varphi^\star(f \circ \rho_1) = \varphi^\star(\rho_2)$ and so $f \circ \rho_1 = \rho_2$ by the injectivity of $\varphi^\star$ for $\B{H}_2$. Hence $\varphi^\sharp$ is bijective on morphisms, which proves the claim. As $\varphi^{alg}$ is the morphism of inverse limits induced by $\varphi^\sharp$ and $\varphi^\sharp$ identifies the two inverse systems, $\varphi^{alg}$ is an isomorphism. The compatibility $\varphi^{alg} \circ \iota^{alg}_\Delta = \iota^{alg}_\Gamma \circ \varphi$ holds by construction.
\end{proof}

\subsection{Abstract Profinite Equivalence}

Let $\varphi\colon \widehat{\Gamma} \to \widehat{\Delta}$ be an isomorphism. As $\varphi$ is a homeomorphism, for each $w \in \Cal{V}$, the induced map
\[ \varphi^\star\colon \Hom_c(\widehat{\Delta},\B{G}(\Omega_w)) \longrightarrow \Hom_c(\widehat{\Gamma},\B{G}(\Omega_w)) \]
is a bijection and a homeomorphism for the compact-open topologies. For $w \in \Cal{V}_f$, the map $\Psi_w$ from \S 1 is the composition $\iota_\Gamma^\star \circ \varphi^\star \circ (\iota_\Delta^\star)^{-1}$ and so is the unique map such that the diagram
\[ \begin{tikzcd} \Hom_c(\widehat{\Delta},\B{G}(\Omega_w)) \arrow[rr,"\varphi^\star"] \arrow[dd,"\iota_\Delta^\star"'] & & \Hom_c(\widehat{\Gamma},\B{G}(\Omega_w)) \arrow[dd,"\iota_\Gamma^\star"] \\ & & \\ \Hom_b(\Delta,\B{G}(\Omega_w)) \arrow[rr,"\Psi_w"']& & \Hom_b(\Gamma,\B{G}(\Omega_w)) \end{tikzcd} \]
commutes.

\begin{proof}[Proof of Theorem \ref{T:ProfEq}]
By Theorem \ref{T:MainHom} (2) and Lemma \ref{L:1}, the maps $\iota_\Delta^\star$ and $\iota_\Gamma^\star$ in the diagram are bijective homeomorphisms, which gives (1). For (2), each of the three maps is equivariant for conjugation by $\B{G}(\Omega)$ and the closures of $\tau(\Delta)$ and $\Psi_w(\tau)(\Gamma)$ in $\B{G}(\Omega_w)$ are both equal to $\tau_w(\widehat{\Delta}) = (\tau_w \circ \varphi)(\widehat{\Gamma})$. As Zariski closed subsets of $\B{G}(\Omega)$ are closed in $\B{G}(\Omega_w)$, the remaining assertions of (2) follow. For (3), assume that $\B{G}$ is reductive. The isomorphism $\varphi$ induces a bijection $\X(\widehat{\Delta},\B{G}(\Omega)) \to \X(\widehat{\Gamma},\B{G}(\Omega))$ which maps $\X_c(\widehat{\Delta},\B{G}(\Omega_w))$ onto $\X_c(\widehat{\Gamma},\B{G}(\Omega_w))$ and $\X_f(\widehat{\Delta},\B{G}(\Omega))$ onto $\X_f(\widehat{\Gamma},\B{G}(\Omega))$. Composing with the bijections from Theorem \ref{T:MainChar} (2) for $\Delta$ and $\Gamma$ gives a bijection $\overline{\Psi_w}\colon \X_b(\Delta,\B{G}(\Omega_w)) \to \X_b(\Gamma,\B{G}(\Omega_w))$ that sends the character of $\tau$ to the character of $\Psi_w(\tau)$ for all $\tau \in \Hom_b(\Delta,\B{G}(\Omega_w))$. By Lemma \ref{L:FinInf}, $\overline{\Psi_w}$ maps $\X_f(\Delta,\B{G}(\Omega))$ onto $\X_f(\Gamma,\B{G}(\Omega))$.
\end{proof}

We can now state precisely the relationship between the $\Hom$ and character spaces via the quotient maps. Using $\varphi^\star$ to identify $\Hom_c(\widehat{\Delta},\B{G}(\Omega))$ with $\Hom_c(\widehat{\Gamma},\B{G}(\Omega))$, we see that $\Hom(\Gamma,\B{G}(\Omega))$ and $\Hom(\Delta,\B{G}(\Omega))$ are both quotients of $\Hom_c(\widehat{\Gamma},\B{G}(\Omega))$ via the maps $\iota_\Gamma^\star$ and $\iota_\Delta^\star \circ (\varphi^\star)^{-1}$. These correspond to two equivalence relations $\sim_\Gamma$ and $\sim_\Delta$ on $\Hom_c(\widehat{\Gamma},\B{G}(\Omega))$ and both are the identity relation on each piece $\Hom_c(\widehat{\Gamma},\B{G}(\Omega_w))$. There is a bijection between the coverings $\set{\Hom_b(\Delta,\B{G}(\Omega_w))}_{w \in \Cal{V}_f}$ and $\set{\Hom_b(\Gamma,\B{G}(\Omega_w))}_{w \in \Cal{V}_f}$ coming from the $\set{\Psi_w}_{w \in \Cal{V}_f}$. Moreover, for each $w \in \Cal{V}_f$, the diagram
\[ \begin{tikzcd} & \Hom_c(\widehat{\Gamma},\B{G}(\Omega_w)) \arrow[rd,"\iota_\Gamma^\star"] \arrow[ld,"\iota_\Delta^\star \circ (\varphi^\star)^{-1}"'] & \\ \Hom_b(\Delta,\B{G}(\Omega_w)) \arrow[rr,"\Psi_w"'] & & \Hom_b(\Gamma,\B{G}(\Omega_w)) \end{tikzcd} \]
commutes. In order to obtain a global bijection $\Hom(\Delta,\B{G}(\Omega)) \to \Hom(\Gamma,\B{G}(\Omega))$ that restricts to $\Psi_w$ on each piece, we need to know that
\[ \Psi_w = \Psi_{w'} \quad \text{ on } \Hom_b(\Delta,\B{G}(\Omega_w)) \cap \Hom_b(\Delta,\B{G}(\Omega_{w'})) \]
for all $w,w' \in \Cal{V}_f$, and similarly for the inverses. This holds if and only if the equivalence relations $\sim_\Gamma$ and $\sim_\Delta$ are equal. When the profinite equivalence is induced by a homomorphism $\Delta \to \Gamma$, Theorem \ref{T:Groth} (1) shows that these two equivalence relations are the same. Without the arrow $\Delta \to \Gamma$, the independence of the representation theory of $\widehat{\Gamma}$ at distinct primes imposes no such condition and the local maps $\Psi_w$ need not be compatible, as the following example shows. In certain situations, we can get a global map; see Corollary \ref{C:2}.

\begin{ex}\label{Ex:NoGlue}
Let $\Gamma = \Delta = \Z$ and $\B{G} = \GL_1$ so that $\Hom(\Z,\Omega^\times) = \Omega^\times$ via $\psi \mapsto \psi(1)$. For $w \in \Cal{V}_f$, we see that $x \in \Omega^\times$ is bounded at $w$ if and only if $\abs{x}_w = 1$. Let $\varphi\colon \widehat{\Z} \to \widehat{\Z}$ be multiplication by the unit $u = (u_\ell) \in \prod_{\ell \in \mathrm{P}} \Z_\ell^\times = \widehat{\Z}^\times$ with $u_5 = -1$ and $u_\ell = 1$ for $\ell \ne 5$. Then $\Psi_w(x)$ is the value at $u$ of the extension of $k \mapsto x^k$ to $\widehat{\Z}$ that is continuous with respect to $T_w$. Take $x = 2$ and $w \mid 3$, $w' \mid 5$. The closure of $\Z$ in $\Omega_w$ is $\Z_3$ and the extension of $k \mapsto 2^k$ factors through $\widehat{\Z} \to \Z/2\Z \times \Z_3$ under which $u$ and $1$ have the same image. Hence $\Psi_w(2) = 2$. The closure of $\Z$ in $\Omega_{w'}$ is $\Z_5$ and writing $2 = \omega \cdot (2/\omega)$ where $\omega \in \Z_5$ is the root of unity of order $4$ with $\omega \equiv 2 \mod 5$, the extension of $k \mapsto 2^k$ is $a \mapsto \omega^{a}(2/\omega)^{a_5}$ where $a_5$ is the component of $a$ in $\Z_5$ and $\omega^a$ depends only on $a$ modulo $4$. Hence
\[ \Psi_{w'}(2) = \omega (2/\omega)^{-1} = \omega^2/2 = -1/2 \ne \Psi_w(2). \]
Here $\Gamma = \Delta$ and the identity map of $\widehat{\Z}$ induces compatible maps. The point is that the compatibility of the maps $\Psi_w$ depends on the isomorphism $\varphi$ and is not a consequence of $\widehat{\Gamma} \cong \widehat{\Delta}$.
\end{ex}

We also have the same diagram on the level of the character spaces. Specifically, for each $w \in \Cal{V}_f$, the following diagram commutes.
\[ \begin{tikzcd} & \X_c(\widehat{\Gamma},\B{G}(\Omega_w)) \arrow[rd,"\overline{\iota_\Gamma^\star}"] \arrow[ld,"\overline{\iota_\Delta^\star} \circ (\varphi^\star)^{-1}"'] & \\ \X_b(\Delta,\B{G}(\Omega_w)) \arrow[rr,"\overline{\Psi_w}"'] & & \X_b(\Gamma,\B{G}(\Omega_w)) \end{tikzcd} \]
We also have the same compatibility issues with regard to upgrading the correspondence to a global map.

\section{$\B{G}$--rigid and Super-rigid Groups}

In this section, we prove Theorem \ref{T:3}, Corollary \ref{C:1}, and Corollary \ref{C:2}. Throughout, we assume that $\B{G}$ is reductive. For $\B{G} = \SL_2$, the invariance of the number of Zariski dense characters under profinite equivalence was proven in \cite[Prop 4.1]{BMRS1} by a counting argument at almost all primes; the Baire category argument below replaces the counting and handles all reductive $\B{G}$. We first record the fact about the topologies $T_w$ that drives the argument. For an affine variety $Z$ over $\Omega$ and $w \in \Cal{V}$, we endow $Z(\Omega)$ with the topology induced by $T_w$ via any closed embedding of $Z$ in an affine space; the result is independent of the embedding.

\begin{lemma}\label{L:Baire}
Let $w \in \Cal{V}_f$ and let $Z$ be an irreducible affine variety over $\Omega$ of positive dimension. Then every non-empty subset of $Z(\Omega)$ that is open in the topology induced by $T_w$ is Zariski dense in $Z$. Consequently, no non-empty open subset of $Z(\Omega)$ is contained in a countable union of proper Zariski closed subsets of $Z$.
\end{lemma}

\begin{proof}
Let $U'$ be a non-empty open subset of $Z(\Omega)$, let $z \in U'$, and suppose that the Zariski closure $Z'$ of $U'$ is a proper subset of $Z$. Since $Z$ is irreducible of positive dimension, there is an irreducible curve $C \subset Z$ through $z$ that is not contained in $Z'$ (intersect $Z$ with generic hyperplanes through $z$), and so $C \cap Z'$ is finite. Let $\nu\colon \widetilde{C} \to C$ be the normalization of $C$. The map $\nu$ is surjective with finite fibers, and is continuous for the topologies induced by $T_w$ as it is a morphism. As $\widetilde{C}$ is a smooth curve and $\Omega_w$ is a complete valued field, the implicit function theorem (see \cite[Part II, Ch.~III]{Serre}) shows that every point of $\widetilde{C}(\Omega)$ has a neighborhood that is homeomorphic to an open subset of $\Omega_w$, and such a neighborhood is infinite. Taking $\widetilde{z} \in \nu^{-1}(z)$, the set $\nu^{-1}(U' \cap C)$ is a neighborhood of $\widetilde{z}$ and so is infinite. As $\nu$ has finite fibers, $U' \cap C$ is infinite, which contradicts $U' \cap C \subset C \cap Z'$. Hence $Z' = Z$. For the second assertion, note that $Z(\Omega)$ is a closed subset of an affine space over $\Omega_w$ and so is a complete metric space, and that a proper Zariski closed subset of $Z$ is closed with empty interior by the first assertion. The Baire category theorem then shows that a countable union of proper Zariski closed subsets of $Z$ has empty interior.
\end{proof}

\begin{proof}[Proof of Theorem \ref{T:3}]
Note that (2) follows from (1). For (1), (a) implies (b) by Theorem \ref{T:MainChar} (2) and (b) implies (c) by definition. To prove that (c) implies (a), we assume that $\Gamma$ is not $\B{G}$--rigid and find $w \in \Cal{V}_f$ such that $\X_{c,\infty}(\widehat{\Gamma},\B{G}(\Omega_w))$ is infinite. As $\X(\Gamma,\B{G}(\Omega))$ is an affine variety over $\Omega$ with infinitely many points, it has an irreducible component $Y$ of positive dimension. Let $Z \subset \Hom(\Gamma,\B{G}(\Omega))$ be an irreducible, Zariski closed subset whose image in $\X(\Gamma,\B{G}(\Omega))$ is Zariski dense in $Y$; such a $Z$ exists as the preimage of $Y$ has finitely many irreducible components, and $Z$ has positive dimension as $Y$ does. Fix $\psi_0 \in Z$ and, by Lemma \ref{L:Basic} (3), fix $w \in \Cal{V}_f$ such that $\psi_0$ is bounded at $w$. By Lemma \ref{L:Basic} (1), the set $U = Z \cap \Hom_b(\Gamma,\B{G}(\Omega_w))$ is a non-empty subset of $Z$ that is open in the topology induced by $T_w$. By Lemma \ref{L:Baire}, $U$ is not contained in a countable union of proper Zariski closed subsets of $Z$. The set $\X_f(\Gamma,\B{G}(\Omega))$ is countable since $\Gamma$ has countably many finite quotients and a finite group has finitely many homomorphisms to $\B{G}(\Omega)$ up to conjugation (see \cite{Weil}). Moreover, each fiber of the map $Z \to Y$ is a proper Zariski closed subset of $Z$ since $Y$ has positive dimension. Hence, for every finite subset $F \subset Y$, the set $U$ is not contained in the preimage of $\X_f(\Gamma,\B{G}(\Omega)) \cup F$ in $Z$. It follows that the image of $U$ in $Y$ contains infinitely many elements that are not in $\X_f(\Gamma,\B{G}(\Omega))$. As the image of $U$ is contained in $\X_b(\Gamma,\B{G}(\Omega_w))$, we see that $\X_{b,\infty}(\Gamma,\B{G}(\Omega_w))$ is infinite and so $\X_{c,\infty}(\widehat{\Gamma},\B{G}(\Omega_w))$ is infinite by Lemma \ref{L:FinInf}.
\end{proof}

\begin{rem}
The set $\X_c(\widehat{\Gamma},\B{G}(\Omega))$ can be infinite even when $\widehat{\Gamma}$ is $\B{G}$--rigid. In fact, when $\widehat{\Gamma}$ is $\B{G}$--rigid, Theorem \ref{T:MainChar} (4) and Lemma \ref{L:FinInf} show that $\abs{\X_c(\widehat{\Gamma},\B{G}(\Omega))}  < \infty$ if and only if $\X_{c,\infty}(\widehat{\Gamma},\B{G}(\Omega)) = \emptyset$. For instance, $\Gamma = \SL(n,\Z)$ with $n \geq 3$ is $\SL_n$--rigid by Margulis super-rigidity \cite{Margulis} and $\widehat{\Gamma} = \SL(n,\widehat{\Z})$ by \cite{BMS}. The profinite packet of the class of the inclusion $\SL(n,\Z) \to \SL(n,\Omega)$ is infinite and, for $w \mid p$, it contains the class of the projection $\SL(n,\widehat{\Z}) \to \SL(n,\Z_p) \leq \SL(n,\Omega_w)$ where $\Z_p$ is the closure of $\Z$ in $\Omega_w$.
\end{rem}

\begin{proof}[Proof of Corollary \ref{C:1}]
An isomorphism $\widehat{\Gamma} \to \widehat{\Delta}$ induces a bijection $\X_c(\widehat{\Delta},\B{G}(\Omega_w)) \to \X_c(\widehat{\Gamma},\B{G}(\Omega_w))$ for all $w \in \Cal{V}$. Hence $\widehat{\Gamma}$ is $\B{G}$--rigid if and only if $\widehat{\Delta}$ is $\B{G}$--rigid, and likewise for $p$--adic super-rigidity. The result now follows from Theorem \ref{T:3}.
\end{proof}

\begin{proof}[Proof of Corollary \ref{C:2}]
As $\X(\Gamma,\B{G}(\Omega))$ is finite, by Lemma \ref{L:Basic} (2), there exists $w \in \Cal{V}_f$ with $\X_b(\Gamma,\B{G}(\Omega_w)) = \X(\Gamma,\B{G}(\Omega))$. By Theorem \ref{T:ProfEq} (3),
\[ \abs{\X(\Gamma,\B{G}(\Omega))} = \abs{\X_b(\Gamma,\B{G}(\Omega_w))} = \abs{\X_b(\Delta,\B{G}(\Omega_w))} \leq \abs{\X(\Delta,\B{G}(\Omega))}. \]
By Corollary \ref{C:1}, $\Delta$ is $\B{G}$--rigid and so the same argument applied to $\varphi^{-1}$ gives the reverse inequality. Hence $\X_b(\Delta,\B{G}(\Omega_w)) = \X(\Delta,\B{G}(\Omega))$.
\end{proof}

\section{Congruence Completions of $\SL(2,\mathcal{O}_E)$}\label{S:Cong}

In this section, we prove Theorem \ref{T:NonExist}. Throughout, $E$ is either $\Q$ or an imaginary quadratic extension of $\Q$, $\mathcal{O}_E$ is its ring of integers, and we fix an embedding $E \subset \Omega$. We set
\[ \mathrm{S}_E = \SL(2,\widehat{\mathcal{O}_E}) = \prod_{\ell \in \mathrm{P}} \SL(2,\mathcal{O}_E \otimes \Z_\ell), \]
where the tensor product is over $\Z$. As $\mathrm{S}_E$ is the closure of the finitely generated group $\SL(2,\mathcal{O}_E)$, it is topologically finitely generated, and so the group $\mathrm{H}_E = \Hom_c(\mathrm{S}_E,\set{\pm 1})$ of continuous homomorphisms $\mathrm{S}_E \to \set{\pm 1}$ is finite, and we set $t_E = \abs{\mathrm{H}_E}[E:\Q]$. As $E/\Q$ is Galois, $\Gal(E/\Q)$ is the set of embeddings $E \to \Omega$ and has order $[E:\Q]$.

For $w \in \Cal{V}_\ell$, we denote the closures of $\Q$, $\Z$, $E$, and $\mathcal{O}_E$ in $\Omega_w$ by $\Q_\ell$, $\Z_\ell$, $E_w$, and $R_w$, respectively. The field $E_w$ is the completion of $E$ at the place induced by $w$, is an extension of $\Q_\ell$ of degree at most $2$, and $R_w$ is its ring of integers. For $\sigma \in \Gal(E/\Q)$, the map $x \otimes a \mapsto \sigma(x)a$ is a continuous, surjective ring homomorphism $\sigma_w\colon \mathcal{O}_E \otimes \Z_\ell \to R_w$ and we let
\[ \pr_{w,\sigma}\colon \mathrm{S}_E \longrightarrow \SL(2,\mathcal{O}_E \otimes \Z_\ell) \longrightarrow \SL(2,R_w) \leq \SL(2,\Omega_w) \]
be the projection followed by the homomorphism induced by $\sigma_w$. The homomorphism $\pr_{w,\sigma}$ is a continuous, surjective homomorphism of profinite groups onto $\SL(2,R_w)$ and so is an open map. Open subgroups of $\SL(2,R_w)$ have finite index in $\SL(2,R_w)$, which is Zariski dense in $\SL(2,\Omega)$, and so are Zariski dense in $\SL(2,\Omega)$. Consequently, every non-empty open subset of $\SL(2,R_w)$ is Zariski dense in $\SL(2,\Omega)$. We will also use that, for $\sigma \in \Gal(E/\Q)$, the $\Q_\ell$--linear extension $E \otimes_\Q \Q_\ell \to E_w$ of $\sigma_w$ induces a homomorphism of $\Q_\ell$--Lie algebras $\mathfrak{sl}(2,E \otimes_\Q \Q_\ell) \to \mathfrak{sl}(2,E_w) \leq \mathrm{M}(2,\Omega_w)$ and that
\[ \mathfrak{sl}(2,E \otimes_\Q \Q_\ell) \otimes_{\Q_\ell} \Omega = \mathfrak{sl}(2,E \otimes_\Q \Omega) = \bigoplus_{\sigma \in \Gal(E/\Q)} \mathfrak{sl}(2,\Omega), \]
where the projection to the factor indexed by $\sigma$ is the $\Omega$--linear extension of the homomorphism induced by $\sigma_w$. Finally, for an open subgroup $U \leq \mathrm{S}_E$, we use the notation of \S \ref{SS:Char} for the discrete group $U$. Thus $\X_c(U,\SL(2,\Omega_w))$ is the image in $\X(U,\SL(2,\Omega))$ of the set of homomorphisms $U \to \SL(2,\Omega)$ that are continuous with respect to $T_w$, and $\X_{c,\infty}(U,\SL(2,\Omega_w))$ is the complement of $\X_f(U,\SL(2,\Omega))$ in it. When $U$ is the closure of $\iota(\Gamma')$ for a finite index subgroup $\Gamma'$ of a group $\Gamma$ with $\widehat{\Gamma} = \mathrm{S}_E$, the identification $U \cong \widehat{\Gamma'}$ is a homeomorphism and these sets agree with those of \S \ref{SS:Char} for $\widehat{\Gamma'}$.

\subsection{Continuous Representations of Open Subgroups of $\mathrm{S}_E$}

\begin{lemma}\label{L:LieStep}
Let $U \leq \mathrm{S}_E$ be an open subgroup, let $w \in \Cal{V}_\ell$, and let $\widehat{\psi}\colon U \to \SL(2,\Omega_w)$ be a continuous homomorphism with infinite image.
\begin{itemize}
\item[(1)]
There is an open subgroup $N$ of $\prod_{q \ne \ell} \SL(2,\mathcal{O}_E \otimes \Z_q)$ that is contained in $U$, is normal in $\mathrm{S}_E$, and on which $\widehat{\psi}$ is trivial.
\item[(2)]
There exist $\sigma \in \Gal(E/\Q)$, $g \in \GL(2,\Omega)$, and an open subgroup $V$ of $\SL(2,\mathcal{O}_E \otimes \Z_\ell)$ that is contained in $U$ and normal in $\mathrm{S}_E$ such that $g\widehat{\psi}(v)g^{-1} = \pr_{w,\sigma}(v)$ for all $v \in V$.
\item[(3)]
If $\sigma' \in \Gal(E/\Q)$, $g' \in \GL(2,\Omega)$, and $V'$ also satisfy (2), then $\sigma' = \sigma$.
\end{itemize}
\end{lemma}

\begin{proof}
For (1), by Lemma \ref{L:Compact} (2), $\widehat{\psi}(U)$ has an open pro--$\ell$ subgroup $H$. As $\widehat{\psi}^{-1}(H)$ is open in $\mathrm{S}_E$, there is an integer $m \geq 1$ such that $\widehat{\psi}^{-1}(H)$ contains $N = \prod_{q \ne \ell} N_q$, where $N_q$ is the kernel of the reduction map $\SL(2,\mathcal{O}_E \otimes \Z_q) \to \SL(2,(\mathcal{O}_E \otimes \Z_q)/m(\mathcal{O}_E \otimes \Z_q))$. The subgroup $N$ is open in $\prod_{q \ne \ell} \SL(2,\mathcal{O}_E \otimes \Z_q)$ and normal in $\mathrm{S}_E$. For $q \mid m$, the group $N_q$ is pro--$q$. For $q \nmid m$, we have $N_q = \SL(2,\mathcal{O}_E \otimes \Z_q)$, and since $\mathcal{O}_E \otimes \Z_q$ is a finite product of complete discrete valuation rings, $N_q$ is topologically generated by its two root subgroups of upper and lower triangular unipotent matrices, each of which is isomorphic to the pro--$q$ group $(\mathcal{O}_E \otimes \Z_q,+)$. Hence $N$ is topologically generated by pro--$q$ subgroups with $q \ne \ell$. As every continuous homomorphism from a pro--$q$ group to a pro--$\ell$ group is trivial, $\widehat{\psi}$ is trivial on each of these subgroups and hence on $N$.

For (2), set $U_\ell = U \cap \SL(2,\mathcal{O}_E \otimes \Z_\ell)$, an open subgroup of the $\ell$--adic Lie group $\SL(2,\mathcal{O}_E \otimes \Z_\ell)$, whose Lie algebra over $\Q_\ell$ is $\mathfrak{sl}(2,E \otimes_\Q \Q_\ell)$. The group $\GL(2,\Omega_w)$ is the group of units of the Banach algebra $\mathrm{M}(2,\Omega_w)$ over $\Q_\ell$ and so is a Lie group over $\Q_\ell$ in the sense of \cite[Ch.~III]{Bou} with Lie algebra $\mathrm{M}(2,\Omega_w)$; it is not finite dimensional over $\Q_\ell$, but the results from \cite{Bou} that we use do not require this. By \cite[Ch.~III, \S 8, no.~1, Theorem 1]{Bou}, the restriction of $\widehat{\psi}$ to $U_\ell$ is analytic and so, by \cite[Ch.~III, \S 4, no.~4, Proposition 8]{Bou}, there is a homomorphism of $\Q_\ell$--Lie algebras $\theta\colon \mathfrak{sl}(2,E \otimes_\Q \Q_\ell) \to \mathrm{M}(2,\Omega_w)$ with $\widehat{\psi}(\exp(X)) = \exp(\theta(X))$ for all $X$ in a neighborhood of $0$. If $\theta = 0$, then $\widehat{\psi}$ is trivial on an open subgroup $V_0$ of $U_\ell$ and hence on the open subgroup $NV_0$ of $U$, contradicting the assumption that $\widehat{\psi}$ has infinite image. Hence $\theta \ne 0$. Let $\theta_\Omega$ be the $\Omega$--linear extension of $\theta$ to $\bigoplus_{\sigma} \mathfrak{sl}(2,\Omega)$. The image of $\theta_\Omega$ is a non-zero semisimple subalgebra of $\mathfrak{gl}(2,\Omega)$ and so is $\mathfrak{sl}(2,\Omega)$, and the kernel of $\theta_\Omega$ is an ideal with quotient $\mathfrak{sl}(2,\Omega)$ and so is the sum of all but one of the factors. Let $\sigma$ be the index of the remaining factor. The restriction of $\theta_\Omega$ to this factor is an automorphism of $\mathfrak{sl}(2,\Omega)$ and every automorphism of $\mathfrak{sl}(2,\Omega)$ is conjugation by an element of $\GL(2,\Omega)$. Hence there exists $g \in \GL(2,\Omega)$ such that $g\theta(X)g^{-1}$ is the image of $X$ under the homomorphism induced by $\sigma_w$ for all $X \in \mathfrak{sl}(2,E \otimes_\Q \Q_\ell)$. The latter homomorphism is the one associated to $\pr_{w,\sigma}$ in the same way that $\theta$ is associated to $\widehat{\psi}$. As conjugation by $g$ commutes with $\exp$, we see that $g\widehat{\psi}g^{-1}$ and $\pr_{w,\sigma}$ agree on a neighborhood of the identity in $U_\ell$ and hence on an open subgroup of $U_\ell$. This open subgroup contains a principal congruence subgroup $V$ of $\SL(2,\mathcal{O}_E \otimes \Z_\ell)$, which is normal in $\mathrm{S}_E$ as the other factors of $\mathrm{S}_E$ commute with it.

For (3), the homomorphisms $\pr_{w,\sigma}$ and $\pr_{w,\sigma'}$ are conjugate by $g'g^{-1}$ on the open subgroup $V \cap V'$. The associated Lie algebra homomorphisms are then conjugate by $g'g^{-1}$ as well, since a Lie algebra homomorphism $\theta$ with $\widehat{\psi} \circ \exp = \exp \circ \theta$ near $0$ is determined by $\widehat{\psi}$ on any open subgroup. The $\Omega$--linear extensions of these homomorphisms are the projections to the factors indexed by $\sigma$ and $\sigma'$ and so $\sigma = \sigma'$.
\end{proof}

\begin{lemma}\label{L:Classify}
Let $U \leq \mathrm{S}_E$ be an open subgroup and let $w \in \Cal{V}_f$.
\begin{itemize}
\item[(1)]
Every continuous homomorphism $\widehat{\psi}\colon U \to \SL(2,\Omega_w)$ with infinite image is conjugate in $\GL(2,\Omega)$ to $\eta \cdot (\pr_{w,\sigma}|_U)$ for some continuous homomorphism $\eta\colon U \to \set{\pm 1}$ and some $\sigma \in \Gal(E/\Q)$.
\item[(2)]
The set $\X_{c,\infty}(U,\SL(2,\Omega_w))$ is finite.
\item[(3)]
The set $\X_{c,\infty}(\mathrm{S}_E,\SL(2,\Omega_w))$ consists of the classes of the homomorphisms $\eta \cdot \pr_{w,\sigma}$ for $(\eta,\sigma) \in \mathrm{H}_E \times \Gal(E/\Q)$, and these $t_E$ classes are distinct.
\end{itemize}
\end{lemma}

\begin{proof}
For (1), let $w \mid \ell$ and take $\sigma$, $g$, and $V$ as in Lemma \ref{L:LieStep} (2). Replacing $\widehat{\psi}$ by $g\widehat{\psi}g^{-1}$, we can assume that $\widehat{\psi}$ and $\pr_{w,\sigma}$ agree on $V$. For $u \in U$ and $v \in V$, we have $uvu^{-1} \in V$ as $V$ is normal in $\mathrm{S}_E$, and so
\[ \widehat{\psi}(u)\pr_{w,\sigma}(v)\widehat{\psi}(u)^{-1} = \pr_{w,\sigma}(u)\pr_{w,\sigma}(v)\pr_{w,\sigma}(u)^{-1}. \]
Hence $\eta(u) = \widehat{\psi}(u)\pr_{w,\sigma}(u)^{-1}$ centralizes $\pr_{w,\sigma}(V)$. As $\pr_{w,\sigma}(V)$ is an open subgroup of $\SL(2,R_w)$, it is Zariski dense in $\SL(2,\Omega)$ and so $\eta(u)$ is central in $\SL(2,\Omega)$. Thus $\eta$ takes values in $\set{\pm 1}$, and since these values are central, $\eta$ is a homomorphism. It is continuous as $\widehat{\psi}$ and $\pr_{w,\sigma}$ are, and $\widehat{\psi} = \eta \cdot (\pr_{w,\sigma}|_U)$.

For (2), every element of $\X_{c,\infty}(U,\SL(2,\Omega_w))$ is the class of a continuous homomorphism $U \to \SL(2,\Omega_w)$ with infinite image. As $U$ is topologically finitely generated, $\Hom_c(U,\set{\pm 1})$ is finite and so, by (1), $\X_{c,\infty}(U,\SL(2,\Omega_w))$ has at most $\abs{\Hom_c(U,\set{\pm 1})}[E:\Q]$ elements.

For (3), let $(\eta,\sigma) \in \mathrm{H}_E \times \Gal(E/\Q)$. The homomorphism $\eta \cdot \pr_{w,\sigma}$ is continuous and its image contains $\pr_{w,\sigma}(\ker \eta)$, which is Zariski dense in $\SL(2,\Omega)$. Hence $\eta \cdot \pr_{w,\sigma}$ is completely reducible with infinite image and its class lies in $\X_{c,\infty}(\mathrm{S}_E,\SL(2,\Omega_w))$ by \S \ref{SS:Char}. By (1), every element of $\X_{c,\infty}(\mathrm{S}_E,\SL(2,\Omega_w))$ is such a class. Now assume that $\eta \cdot \pr_{w,\sigma}$ and $\eta' \cdot \pr_{w,\sigma'}$ have the same class. As both are completely reducible, they are conjugate by some $h \in \SL(2,\Omega)$. The kernels of $\eta$ and $\eta'$ are open and normal in $\mathrm{S}_E$ and so contain principal congruence subgroups $V$ and $V'$ of $\SL(2,\mathcal{O}_E \otimes \Z_\ell)$. The homomorphism $\widehat{\psi} = \eta \cdot \pr_{w,\sigma}$ agrees with $\pr_{w,\sigma}$ on $V$, while $h\widehat{\psi}h^{-1} = \eta' \cdot \pr_{w,\sigma'}$ agrees with $\pr_{w,\sigma'}$ on $V'$. Hence $\sigma = \sigma'$ by Lemma \ref{L:LieStep} (3). Taking traces, we have $\eta(u)\Tr(\pr_{w,\sigma}(u)) = \eta'(u)\Tr(\pr_{w,\sigma}(u))$ for all $u \in \mathrm{S}_E$. The set of $u$ with $\eta(u) \ne \eta'(u)$ is a union of cosets of the open subgroup $\ker \eta \cap \ker \eta'$. If it were non-empty, its image under the open map $\pr_{w,\sigma}$ would be a non-empty open subset of $\SL(2,R_w)$ on which the trace vanishes. As non-empty open subsets of $\SL(2,R_w)$ are Zariski dense in $\SL(2,\Omega)$ and the trace is a non-zero regular function on $\SL(2,\Omega)$, this is impossible. Hence $\eta = \eta'$.
\end{proof}

\subsection{Groups with Profinite Completion $\mathrm{S}_E$}

For the rest of this section, we assume that $\Gamma$ is a finitely generated group with $\widehat{\Gamma} \cong \mathrm{S}_E$, and we fix an isomorphism so that $\iota\colon \Gamma \to \mathrm{S}_E$ is an injective homomorphism with dense image. We set
\[ \Gamma_0 = \bigcap_{\eta \in \mathrm{H}_E} \ker(\eta \circ \iota), \]
which has finite index in $\Gamma$ as $\mathrm{H}_E$ is finite. We will derive a contradiction from these assumptions. The arguments in this subsection follow \S 4 of \cite{BMRS1}: the counting in Lemma \ref{L:GammaRigid} (2) is that of \cite[Prop 4.1 and Lemma 4.6]{BMRS1}, the integrality argument in Lemma \ref{L:TraceField} (2) is that of \cite[Lemma 4.5]{BMRS1}, the determination of the trace field in Lemma \ref{L:TraceField} (3) follows the proof of \cite[Theorem 4.8]{BMRS1}, and Lemma \ref{L:Integral} follows \cite[Corollary 4.11]{BMRS1}. The difference is that the Galois rigidity hypothesis used there is replaced by Lemma \ref{L:Classify}, which describes the continuous representations of $\mathrm{S}_E$ directly.

\begin{lemma}\label{L:GammaRigid}
\quad
\begin{itemize}
\item[(1)]
Every finite index subgroup of $\Gamma$ is $\SL_2$--rigid.
\item[(2)]
For every $w \in \Cal{V}_f$, we have $\X_{b,\infty}(\Gamma,\SL(2,\Omega_w)) = \X_\infty(\Gamma,\SL(2,\Omega))$ and this set has $t_E$ elements.
\item[(3)]
If $\rho'\colon \Gamma \to \SL(2,\Omega)$ is a homomorphism with Zariski dense image and $w \in \Cal{V}_f$, then there exist $\sigma \in \Gal(E/\Q)$ and $g \in \GL(2,\Omega)$ such that $g\rho'(\gamma)g^{-1} = \pr_{w,\sigma}(\iota(\gamma))$ for all $\gamma \in \Gamma_0$.
\end{itemize}
\end{lemma}

\begin{proof}
For (1), let $\Gamma'$ be a finite index subgroup of $\Gamma$. The closure $U$ of $\iota(\Gamma')$ in $\mathrm{S}_E$ is an open subgroup which is isomorphic to $\widehat{\Gamma'}$. By Lemma \ref{L:Classify} (2), the set $\X_{c,\infty}(\widehat{\Gamma'},\SL(2,\Omega_w))$ is finite for all $w \in \Cal{V}_f$ and so $\Gamma'$ is $\SL_2$--rigid by Theorem \ref{T:3}. For (2), by Lemma \ref{L:Classify} (3) and Lemma \ref{L:FinInf}, $\X_{b,\infty}(\Gamma,\SL(2,\Omega_w))$ has exactly $t_E$ elements for every $w \in \Cal{V}_f$. If $\X_\infty(\Gamma,\SL(2,\Omega))$ had more than $t_E$ elements, we could choose homomorphisms $\psi_1,\dots,\psi_{t_E+1}$ representing distinct elements of it. By Lemma \ref{L:Basic} (2), there would exist $w \in \Cal{V}_f$ at which all of the $\psi_j$ are bounded, and then $\X_{b,\infty}(\Gamma,\SL(2,\Omega_w))$ would have more than $t_E$ elements. Hence $\X_\infty(\Gamma,\SL(2,\Omega))$ has at most $t_E$ elements and, as it contains $\X_{b,\infty}(\Gamma,\SL(2,\Omega_w))$, the two sets are equal. For (3), the class of $\rho'$ lies in $\X_\infty(\Gamma,\SL(2,\Omega))$ and so in $\X_{b,\infty}(\Gamma,\SL(2,\Omega_w))$ by (2). By Lemma \ref{L:FinInf} and Lemma \ref{L:Classify} (3), the class of $\rho'$ is the image under $\overline{\iota^\star}$ of the class of $\eta \cdot \pr_{w,\sigma}$ for some $(\eta,\sigma) \in \mathrm{H}_E \times \Gal(E/\Q)$. That is, $\rho'$ and $\rho'' = (\eta \circ \iota) \cdot (\pr_{w,\sigma} \circ \iota)$ are equivalent. The image of $\rho''$ contains $\pr_{w,\sigma}(\iota(\Gamma_0))$, which is dense in the open subgroup $\pr_{w,\sigma}(\overline{\iota(\Gamma_0)})$ of $\SL(2,R_w)$ and so is Zariski dense in $\SL(2,\Omega)$. Hence $\rho'$ and $\rho''$ are both completely reducible and so are conjugate by some $g \in \GL(2,\Omega)$. As $\eta \circ \iota$ is trivial on $\Gamma_0$, we have $g\rho'(\gamma)g^{-1} = \rho''(\gamma) = \pr_{w,\sigma}(\iota(\gamma))$ for all $\gamma \in \Gamma_0$.
\end{proof}

For the remainder of the section, fix $w_0 \in \Cal{V}_f$ and set $\rho = \pr_{w_0,1} \circ \iota\colon \Gamma \to \SL(2,\Omega)$, where $1$ denotes the identity of $\Gal(E/\Q)$. For a homomorphism $\rho'$ with Zariski dense image and $w \in \Cal{V}_f$, we refer to the conclusion of Lemma \ref{L:GammaRigid} (3) as the \textbf{local description} of $\rho'$ at $w$. Note that the local description of $\rho'$ at $w$ gives $\Tr(\rho'(\gamma)) = \Tr(\pr_{w,\sigma}(\iota(\gamma))) \in R_w$ for all $\gamma \in \Gamma_0$.

\begin{lemma}\label{L:TraceField}
\quad
\begin{itemize}
\item[(1)]
$\rho(\Gamma_0)$ is Zariski dense in $\SL(2,\Omega)$.
\item[(2)]
$\Tr(\rho(\gamma))$ is an algebraic integer for every $\gamma \in \Gamma_0$.
\item[(3)]
The field $E_0 = \Q(\Tr(\rho(\gamma))~:~\gamma \in \Gamma_0)$ is equal to $E$.
\end{itemize}
\end{lemma}

\begin{proof}
For (1), the closure of $\iota(\Gamma_0)$ in $\mathrm{S}_E$ is an open subgroup $U_0$ and $\rho(\Gamma_0)$ is dense in the open subgroup $\pr_{w_0,1}(U_0)$ of $\SL(2,R_{w_0})$, which is Zariski dense in $\SL(2,\Omega)$. As Zariski closed subsets of $\SL(2,\Omega)$ are closed in $\SL(2,\Omega_{w_0})$, the subgroup $\rho(\Gamma_0)$ is Zariski dense.

For (2), by (1) and the local description of $\rho$ at $w$, we have $\Tr(\rho(\gamma)) \in R_w$ and so $\abs{\Tr(\rho(\gamma))}_w \leq 1$ for all $\gamma \in \Gamma_0$ and all $w \in \Cal{V}_f$. It remains to see that an element $x \in \Omega$ with $\abs{x}_w \leq 1$ for all $w \in \Cal{V}_f$ is an algebraic integer. If $x$ is transcendental over $\Q$, then for any prime $p$ there is a field embedding $\Q(x) \to \C_p$ sending $x$ to $1/p$. If $x$ is algebraic over $\Q$ but not an algebraic integer, then its minimal polynomial over $\Q$ has a coefficient that is not in $\Z_{(p)}$ for some prime $p$, and so some root of this polynomial in $\overline{\Q_p}$ is not in the valuation ring of $\overline{\Q_p}$. In either case, there is a field embedding $\Q(x) \to \C_p$ under which the image of $x$ has absolute value greater than $1$. As in the proof of Lemma \ref{L:Basic} (2), this embedding extends to an isomorphism $\Omega \to \C_p$, which gives $w \in \Cal{V}_p$ with $\abs{x}_w > 1$.

For (3), let $\alpha \in \Aut(\Omega)$. The homomorphism $\alpha \circ \rho$ has Zariski dense image and its local description at $w_0$ gives $\sigma \in \Gal(E/\Q)$ with $\alpha(\Tr(\rho(\gamma))) = \Tr(\pr_{w_0,\sigma}(\iota(\gamma)))$ for all $\gamma \in \Gamma_0$. Hence the restriction of $\alpha$ to $E_0$ is determined by $\sigma$ and so there are at most $[E:\Q]$ distinct restrictions to $E_0$ of elements of $\Aut(\Omega)$. By (2), $E_0$ is algebraic over $\Q$, so every embedding $E_0 \to \Omega$ is the restriction of an element of $\Aut(\Omega)$ and hence $[E_0:\Q] \leq [E:\Q] \leq 2$. In particular, $E_0/\Q$ is Galois and $E_0 = \Q = E$ when $E = \Q$. Assume now that $E$ is imaginary quadratic, let $w \in \Cal{V}_q$ for a prime $q$, and let $\sigma$ be as in the local description of $\rho$ at $w$. Then $\Tr(\rho(\Gamma_0)) \subset R_w$ and so $E_0 \subset E_w$. Let $U_0$ be the closure of $\iota(\Gamma_0)$ in $\mathrm{S}_E$ and $W = \pr_{w,\sigma}(U_0)$, an open subgroup of $\SL(2,R_w)$. The set $\Tr(\rho(\Gamma_0))$ is dense in $\Tr(W)$. We claim that $\Tr(W) \not\subset \Q_q$ when $E_w \ne \Q_q$. Indeed, $W$ contains the diagonal matrix with entries $b,b^{-1}$ for all $b \in R_w$ that are sufficiently close to $1$. Taking $b = 1 + x$ with $x \in R_w$ non-zero, sufficiently close to $0$, and of trace $0$ to $\Q_q$, we have $b \notin \Q_q$ and $\mathrm{N}_{E_w/\Q_q}(b) = 1 + \mathrm{N}_{E_w/\Q_q}(x) \ne 1$. If $b + b^{-1}$ were in $\Q_q$, then $X^2 - (b+b^{-1})X + 1$ would be the minimal polynomial of $b$ over $\Q_q$ and $b$ would have norm $1$. Hence $b + b^{-1} \in \Tr(W) - \Q_q$, proving the claim. As $\Q_q$ is closed in $\Omega_w$, it follows that the closure of $E_0$ in $\Omega_w$ is $E_w$ whenever $E_w \ne \Q_q$, and this holds trivially when $E_w = \Q_q$. Since $\Aut(\Omega)$ acts transitively on $\Cal{V}_q$, every place of $E_0$ or of $E$ over $q$ is induced by some $w \in \Cal{V}_q$, and the closure of $E_0$ or of $E$ in $\Omega_w$ is the completion at the induced place. As $E_0$ and $E$ are Galois over $\Q$, a prime $q$ splits completely in $E_0$ if and only if the closure of $E_0$ in $\Omega_w$ is $\Q_q$ for some $w \in \Cal{V}_q$, and likewise for $E$. Hence the same primes split completely in $E_0$ and in $E$, and so $E_0 = E$ by the Chebotarev density theorem (see \cite[Ch.~VII, \S 13]{Neu}).
\end{proof}

\begin{lemma}\label{L:Integral}
There exist a finite index subgroup $\Gamma_1 \leq \Gamma_0$ and $g \in \GL(2,\Omega)$ such that $g\rho(\Gamma_1)g^{-1}$ is a Zariski dense subgroup of $\SL(2,\mathcal{O}_E)$.
\end{lemma}

\begin{proof}
By Lemma \ref{L:TraceField}, $\rho(\Gamma_0)$ is Zariski dense in $\SL(2,\Omega)$ and its traces are algebraic integers that generate $E$. Let $A$ be the $E$--span of $\rho(\Gamma_0)$ in $\mathrm{M}(2,\Omega)$ and $\mathcal{O}$ the $\mathcal{O}_E$--span. Then $A$ is a quaternion algebra over $E$ and $\mathcal{O}$ is an order in $A$. The first assertion is \cite[Theorem 3.2.1]{MR}, which applies after choosing an isomorphism $\Omega \cong \C$, since a Zariski dense subgroup of $\SL(2,\C)$ is non-elementary. For the second assertion, note that $\mathcal{O}$ is a subring of $A$ containing $\mathcal{O}_E$ that spans $A$ over $E$, and that $\Tr(xy) \in \mathcal{O}_E$ for all $x,y \in \mathcal{O}$ since $\Tr$ is $\mathcal{O}_E$--bilinear on $\mathcal{O} \times \mathcal{O}$ and takes values in $\mathcal{O}_E$ on $\rho(\Gamma_0)$. Choosing $x_1,\dots,x_4 \in \rho(\Gamma_0)$ that form an $E$--basis of $A$, the map $y \mapsto (\Tr(yx_1),\dots,\Tr(yx_4))$ is an injective $E$--linear map $A \to E^4$, as the trace form on $A$ is non-degenerate, and it maps $\mathcal{O}$ into $\mathcal{O}_E^4$. Hence $\mathcal{O}$ is a finitely generated $\mathcal{O}_E$--module. By the local description of $\rho$ at $w \in \Cal{V}_f$, the algebra $A$ is conjugate in $\GL(2,\Omega)$ to a subalgebra of $\mathrm{M}(2,E_w)$ whose $E_w$--span is $\mathrm{M}(2,E_w)$, as it contains a Zariski dense subgroup of $\SL(2,\Omega)$. Hence $A \otimes_E E_w \cong \mathrm{M}(2,E_w)$. As every finite place of $E$ is induced by some $w \in \Cal{V}_f$, the algebra $A$ is unramified at every finite place of $E$. Since $E$ has a unique infinite place and the number of places at which a quaternion algebra over a number field is ramified is even, $A$ is unramified at every place of $E$ and so $A \cong \mathrm{M}(2,E)$ (see \cite[Ch.~7]{MR}). An isomorphism $A \to \mathrm{M}(2,E)$ extends to an $\Omega$--algebra automorphism of $\mathrm{M}(2,\Omega)$, which is conjugation by some $g \in \GL(2,\Omega)$ by the Skolem--Noether theorem. Replacing $\rho$ by $g\rho g^{-1}$, we can assume that $A = \mathrm{M}(2,E)$ and so $\rho(\Gamma_0) \leq \SL(2,E)$. The $\mathcal{O}_E$--submodule $L$ of $E^2$ generated by the vectors $xv$ for $x \in \mathcal{O}$ and $v \in \mathcal{O}_E^2$ is finitely generated, contains $\mathcal{O}_E^2$, and is stable under $\rho(\Gamma_0)$. Let $m$ be a positive integer with $mL \subset \mathcal{O}_E^2$ and let $\Gamma_1$ be the finite index subgroup of $\Gamma_0$ consisting of the elements $\gamma$ such that $\rho(\gamma)$ acts trivially on the finite group $L/mL$. For $\gamma \in \Gamma_1$, we have $\rho(\gamma)\mathcal{O}_E^2 \subset \mathcal{O}_E^2 + mL = \mathcal{O}_E^2$ and so $\rho(\Gamma_1) \leq \SL(2,\mathcal{O}_E)$. As $\Gamma_1$ has finite index in $\Gamma_0$ and $\SL(2,\Omega)$ is connected, $\rho(\Gamma_1)$ is Zariski dense.
\end{proof}

\begin{lemma}\label{L:SurjectZ}
Every finitely generated, Zariski dense subgroup $\Lambda$ of $\SL(2,\mathcal{O}_E)$ has a finite index subgroup that surjects $\Z$.
\end{lemma}

\begin{proof}
Fixing an embedding $E \subset \C$, we view $\SL(2,\mathcal{O}_E)$ as a discrete subgroup of $\SL(2,\C)$. By Selberg's lemma, the image of $\Lambda$ in $\PSL(2,\C)$ has a torsion-free subgroup $\Lambda'$ of finite index, and it suffices to show that $\Lambda'$ surjects $\Z$, as the preimage of $\Lambda'$ in $\Lambda$ has finite index and surjects $\Lambda'$. The group $\Lambda'$ is a finitely generated, torsion-free Kleinian group and so $M = \Hy^3/\Lambda'$ is an orientable hyperbolic $3$--manifold with $\pi_1(M) \cong \Lambda'$. The manifold $M$ is non-compact. Indeed, if $\Lambda'$ has infinite covolume, then $M$ has infinite volume, and if $\Lambda'$ has finite covolume, then $E$ is imaginary quadratic and $\Lambda'$ has finite index in the non-cocompact lattice $\PSL(2,\mathcal{O}_E)$. By Scott's compact core theorem \cite{Scott}, $M$ contains a compact submanifold $C$ such that the inclusion $C \to M$ induces an isomorphism of fundamental groups. As $M$ is irreducible, each $2$--sphere component of $\partial C$ bounds a ball in $M$, and this ball does not contain $C$ as $\pi_1(M)$ is non-trivial. Adding these balls to $C$, we can assume that $\partial C$ has no $2$--sphere components. As $M$ is non-compact and connected, $\partial C \ne \emptyset$, and so $\partial C$ is a non-empty union of closed orientable surfaces of positive genus. By the ``half lives, half dies'' principle, a consequence of Poincar\'e--Lefschetz duality (see \cite{Hat}), the rank of $H_1(C;\Q)$ is at least half the rank of $H_1(\partial C;\Q)$ and so is positive. The same argument is used in the proof of \cite[Proposition 7.6]{BMRS1}. Hence $\Lambda' \cong \pi_1(C)$ surjects $\Z$.
\end{proof}

\begin{proof}[Proof of Theorem \ref{T:NonExist}]
Assume that $\Gamma$ is a finitely generated group with $\widehat{\Gamma} \cong \mathrm{S}_E$ and fix the notation above. By Lemma \ref{L:GammaRigid} (1), every finite index subgroup of $\Gamma$ is $\SL_2$--rigid. By Lemma \ref{L:Integral}, there exist a finite index subgroup $\Gamma_1$ of $\Gamma$ and $g \in \GL(2,\Omega)$ such that $\Lambda = g\rho(\Gamma_1)g^{-1}$ is a finitely generated, Zariski dense subgroup of $\SL(2,\mathcal{O}_E)$. By Lemma \ref{L:SurjectZ}, $\Lambda$ has a finite index subgroup $\Lambda'$ that surjects $\Z$. The preimage $\Gamma_2$ of $\Lambda'$ in $\Gamma_1$ has finite index in $\Gamma$ and surjects $\Lambda'$, and hence surjects $\Z$. For $a \in \Omega^\times$, composing a surjection $\Gamma_2 \to \Z$ with the homomorphism $\Z \to \SL(2,\Omega)$ that sends $1$ to the diagonal matrix with entries $a,a^{-1}$ gives a homomorphism $\Gamma_2 \to \SL(2,\Omega)$. Fixing $\gamma \in \Gamma_2$ that maps to $1 \in \Z$, the trace of the image of $\gamma$ is $a + a^{-1}$, which takes infinitely many values as $a$ varies. Hence these homomorphisms have infinitely many distinct characters and $\Gamma_2$ is not $\SL_2$--rigid, which is a contradiction.
\end{proof}



\footnotesize{

DBM: Purdue University, West Lafayette, IN, USA. E-mail: \verb|dmcreyno@purdue.edu|

RS: Houston, TX USA. E-mail: \verb|rfspitler@gmail.com|}


\end{document}